\documentclass[preprint,12pt]{elsarticle}

\usepackage{amsmath,amssymb,amsfonts}
\usepackage{graphicx}
\usepackage{booktabs}
\usepackage{multirow}
\usepackage{color}
\usepackage[hidelinks]{hyperref}

\newtheorem{theorem}{Theorem}[section]
\newtheorem{lemma}[theorem]{Lemma}
\newtheorem{remark}[theorem]{Remark}
\newdefinition{definition}[theorem]{Definition}
\newproof{proof}{Proof}

\newcommand{\bT}{{\mathcal T}_h}
\newcommand{\bE}{{\mathcal E}_h}
\newcommand{\R}{{\mathbb R}}
\newcommand{\bu}{{\mathbf u}}
\newcommand{\bv}{{\mathbf v}}
\newcommand{\bw}{{\mathbf w}}
\newcommand{\bq}{{\mathbf q}}
\newcommand{\bQ}{{\mathbf Q}}
\newcommand{\bpsi}{{\boldsymbol\psi}}

\newcommand{\bn}{{\mathbf n}}
\newcommand{\btau}{{\boldsymbol\tau}}
\newcommand{\be}{{\mathbf e}}

\providecommand{\bs}{{\mathbf s}}

\newcommand{\bg}{{\mathbf g}}
\newcommand{\bc}{{\mathbf c}}
\newcommand{\bxi}{{\boldsymbol\xi}}
\newcommand{\btheta}{{\boldsymbol\theta}}

\newcommand{\eps}{\varepsilon}

\newcommand{\gradw}{\nabla_w}
\newcommand{\vertiii}[1]{|\!|\!|#1|\!|\!|}
\DeclareMathOperator{\curl}{curl}
\DeclareMathOperator{\dvv}{div}

\begin{document}

\begin{frontmatter}

\title{A Slack-Free Primal-Dual Weak Galerkin Method
for div--curl Systems on Polyhedral Partitions}

\author[label1]{Yujie Liu\corref{cor1}}
\ead{liuyj@sustech.edu.cn}
\author[label2]{Junping Wang}
\ead{jwang@nsf.gov}

\cortext[cor1]{Corresponding author}
\address[label1]{Southern University of Science and Technology,
Shenzhen 518055, Guangdong, China}
\address[label2]{National Science Foundation, Alexandria, VA 22314, USA}

\begin{abstract}
We introduce \emph{PDWGSimple}, a simplified primal--dual weak Galerkin
method for div--curl systems that eliminates the auxiliary slack
variable $\bs$ from the scheme of Liu and Wang (2026) while preserving
existence and uniqueness of the primal variable $\bu$. The resulting
formulation uses only three variables, $(\lambda,\bq,\bu)$, yielding a $5\times5$ block
saddle-point element matrix that reduces global degrees of freedom by
$19\%$--$21\%$ and matrix nonzeros by roughly $20\%$ at lowest order on
tetrahedral, hexahedral, and polyhedral meshes without degrading
accuracy and convergence rates. Because removing $\bs$ renders the discrete
system singular, we establish well-posedness by proving consistency
with the exact right-hand side and showing that the null space is restricted to $(\lambda,\bq)$, ensuring a unique primal solution $\bu$. Internal-boundary normal-flux constraints are imposed weakly: the trace of $\lambda$ on each connected internal boundary component $\Gamma_i$ is a single global constant, which acts as a scalar Lagrange multiplier for the flux constraint, and the resulting singular systems are solved via the Moore--Penrose pseudoinverse or LSMR. We also derive an
$O(h^{\theta+\alpha-1})$ a priori error estimate for $\bu$. Numerical experiments on smooth, edge- and
corner-singular, and topologically nontrivial domains confirm first-order convergence in the smooth regime, regularity-limited rates on tetrahedral and hexahedral meshes, and coarse-grid aliasing on polyhedral meshes.

\end{abstract}


\end{frontmatter}

\section{Introduction}\label{sec:intro}

Let $\Omega\subset\R^3$ be an open, bounded Lipschitz polyhedral
domain whose boundary $\Gamma=\partial\Omega$ has $J+1$ connected
components $\Gamma_0,\Gamma_1,\dots,\Gamma_J$, with $\Gamma_0$ the
exterior one. Given functions $f$ and $\bg$, a symmetric and
uniformly positive definite matrix-valued coefficient $\eps$, and
boundary data $\chi$ on $\Gamma$ together with scalar constants
$\alpha_i$, we consider the following div--curl system with tangential
boundary condition: find $\bu$ such that
\begin{equation}\label{eq:dc}
\begin{aligned}
\dvv(\eps\bu) &= f &&\text{in } \Omega,\\
\curl\bu &= \bg &&\text{in } \Omega,\\
\bu\times\bn &= \chi &&\text{on } \Gamma,\\
\langle \eps\bu\cdot\bn_i,1\rangle_{\Gamma_i} &= \alpha_i,
&& i=1,\dots,J,
\end{aligned}
\end{equation}
where $\bn_i$ is a prescribed unit normal direction on $\Gamma_i$.
The system \eqref{eq:dc} arises in electrostatics, magnetostatics and
incompressible fluid mechanics; the flux conditions on the internal
boundary components are necessary to ensure uniqueness of $\bu$ on
domains with non-trivial topology (see \cite{Amrouche1998,Fernandes1997}
and the references therein).

In \cite{LW2026} the authors developed a primal-dual weak Galerkin
(PDWG) finite element method for \eqref{eq:dc}. The method introduces
two dual variables: a scalar $\lambda$ that weakens the divergence
operator through a weak gradient $\gradw$, and a vector-valued
$\bq$ that weakens the curl operator through a weak curl
$\curl_w$. To control the weak divergence of $\bq$, an auxiliary slack
variable $\bs$ is added, and the discrete problem is posed as a
saddle-point system in the four unknowns $(\lambda,\bq,\bs,\bu)$.
The lowest-order scheme ($k=0$) was proved to converge at the optimal
order $O(h)$ in the energy-type norm $\|\eps^{1/2}\be_{\bu}\|$ under
full $H^1$ regularity, and to remain robust under low regularity on
domains with re-entrant corners or nonsmooth data.

In this paper we show that the slack variable $\bs$ can be
completely removed from the formulation without affecting the
existence, uniqueness, and stability of the primal variable $\bu$.
Removing the slack variable, however, does not come for free: the
resulting stiffness matrix is singular, and the discrete problem is a
\emph{singular saddle-point system}. Such systems raise three distinct
mathematical questions. The first is solvability: $KX=b$ has a
solution only when the right-hand side is compatible, a property that
is automatic for nonsingular discretizations but must be examined for singular systems.
The second is uniqueness: the solution is determined at most up to the
kernel, so the scheme is useful only if the physically relevant
component is the same for every solution. The third is numerical computing:
direct factorizations of singular indefinite matrices are unreliable,
whereas Krylov subspace methods for consistent singular systems
converge to a particular, typically minimum-norm, solution whose
fidelity depends on the structure of the kernel
\cite{BenziGolubLiesen2005,FongSaunders2011}. Singular algebraic
systems of this type are classical in mixed and potential
formulations---the pure Neumann problem for the Laplacian being the
simplest example \cite{BochevLehoucq2005}---and the standard remedies
(pinning, regularization, deflation) all modify either the system or
its solution set. The interest of the simplified PDWG scheme is that
no such remedy is needed for the primal variable: as shown in
\S\ref{sec:scheme}, the kernel is confined to the dual block, so that
every least-squares solution yields one and the same discrete $\bu_h$;
the singularity is benign exactly where it matters.

The present paper is motivated by a simple observation: the slack
variable $\bs$ enters the formulation only through the weak divergence
of $\bq$, whereas the primal variable $\bu$ couples to $(\lambda,\bq)$
alone. Removing $\bs$ and the corresponding augmentation therefore
does not change the space in which $\bu$ is sought, and one may ask
whether the resulting simplified scheme still determines $\bu$
uniquely. We answer this question affirmatively. The key points of the
paper are the following.

\begin{itemize}
\item We formulate a simplified PDWG scheme (PDWGSimple) involving only
the unknowns $(\lambda_h,\bq_h,\bu_h)$. The element matrix has the
$5\times5$ block structure
\[
\begin{bmatrix}
A & B & 0 & 0 & 0\\
B^{T} & C & 0 & 0 & D\\
0 & 0 & E & F & 0\\
0 & 0 & F^{T} & H & I\\
0 & D^{T} & 0 & I^{T} & 0
\end{bmatrix},
\]
to be compared with the $8\times8$ block matrix of the original scheme.
On a mesh of $N_T$ elements and $N_F$ faces, the global system has
$7N_T+3N_F$ unknowns, saving $19\%$--$21\%$ of the degrees of freedom
of the original scheme ($8N_T+4N_F$) on all three mesh families
considered; the number of structurally nonzero entries of the
assembled stiffness matrix is reduced by about $20\%$ as well
(\S\ref{sec:solverstat}).
\item In contrast to the original scheme, whose augmented coefficient
matrix is nonsingular, the simplified scheme has a singular matrix.
We establish its well-posedness: the null space is confined to the
$(\lambda,\bq)$ block, i.e., every vector in the kernel has a
vanishing $\bu$-component.
Consequently the $\bu$-component of any least-squares solution is
unique, and the minimum-norm solution computed by the Moore--Penrose
pseudoinverse (or iteratively by LSMR \cite{FongSaunders2011}) solves
the problem without any pollution of the primal variable; this is
confirmed numerically in \S\ref{sec:solverstat}, where all computed
null vectors have a $\bu$-component at the roundoff level. We further
prove that the exactly assembled right-hand side is orthogonal to the
kernel, so the singular system is consistent and a discrete solution
exists (Lemma~\ref{lem:compat}), and we give an exact algebraic
description of the kernel of the boundary-pinned matrix
(Remark~\ref{rem:pinning}).
\item We establish an a priori error estimate for the simplified
scheme: under the $H^\alpha$-regularity assumption on the Helmholtz
decomposition used in \cite{LW2026},
\[
\|\eps^{1/2}(\bu-\bu_h)\|\le C h^{\theta+\alpha-1}\,\|\bu\|_\theta,
\qquad \theta\in(1/2,1],
\]
which coincides with the estimate for the original scheme at the
lowest order. The error equations of the simplified scheme are
precisely those of \cite{LW2026} with all slack-variable terms
removed, and the analysis is correspondingly shorter.
\item We show that the flux constraint
$\langle\eps\bu\cdot\bn_i,1\rangle_{\Gamma_i}=\alpha_i$ is imposed
weakly by taking the trace $\lambda_b|_{\Gamma_i}$ as a single global
constant, which acts as the scalar multiplier for the constraint and
whose Galerkin equation is exactly the discrete flux condition
\eqref{eq:fluxdisc}; an equivalent augmented realization with
per-face multipliers avoids any modification of the element matrices
and replaces the post-processing on $\bs_b$ used in \cite{CDTW2022}.
\item We provide a complete set of numerical experiments on
tetrahedral, hexahedral and polyhedral (hexagonal-prism) meshes for
seven benchmark problems, including edge singularities, L-shaped
domains, a cavity with an internal boundary component, a
through-hole carrying a net circulation, and two-through-hole domains
with identical or different hole shapes, both with smooth and with
corner-singular solutions. Particular attention is paid to the
polyhedral discretization of the irregular domains.
\end{itemize}

The rest of the paper is organized as follows. In
Section~\ref{sec:formulation} we recall the div--curl system and its
weak formulation. Section~\ref{sec:scheme} introduces the simplified
PDWG scheme and analyzes the null space of the coefficient matrix.
Section~\ref{sec:error} establishes an a priori error estimate for the
primal variable. Section~\ref{sec:implementation} discusses the implementation on the
three mesh families, including the construction of the tangential
frames, the treatment of the boundary data $\chi$, and the algebraic
enforcement of the flux constraints. Section~\ref{sec:numerical}
reports the numerical experiments. We close with concluding remarks in
Section~\ref{sec:conclusion}.

\section{The div--curl system and its weak formulation}
\label{sec:formulation} 

We use standard notation for Sobolev spaces. Denote by
$H(\dvv;\Omega)$ and $H(\curl;\Omega)$ the spaces of square-integrable
vector fields with square-integrable divergence and curl,
respectively, and write
\[
H(\dvv_\eps;\Omega)
:=\big\{\bv\in[L^2(\Omega)]^3:\ \dvv(\eps\bv)\in L^2(\Omega)\big\}.
\]
Following \cite{LW2026}, under the compatibility conditions
\begin{equation}\label{eq:compat}
\dvv\bg=0\ \text{in }\Omega,\qquad
\langle\bg\cdot\bn,\rho\rangle_\Gamma
+\langle\chi,\nabla\rho\rangle_\Gamma=0
\quad\forall\,\rho\in H^1(\Omega),
\end{equation}
together with the orthogonality of the data to the tangential
harmonic fields (condition (22) of \cite{LW2026}),
the system \eqref{eq:dc} admits a unique solution
$\bu\in H(\curl;\Omega)\cap H(\dvv_\eps;\Omega)$ (Theorems~1--2 of
\cite{LW2026}). Note that no condition on the total source
$\int_\Omega f\, dx$ is needed here: the exterior boundary carries only the
tangential condition $\bu\times\bn=\chi$, so the flux of $\eps\bu$
through $\Gamma_0$ is an unknown of the problem, and the divergence
theorem gives
$\int_\Omega f\,dx=\int_{\Gamma_0}\eps\bu\cdot\bn\,ds
+\sum_{i=1}^{J}\alpha_i$ a posteriori.

A weak formulation of \eqref{eq:dc} is obtained by testing the
divergence equation against functions $\varphi$ and the curl equation
against functions $\bpsi$ and by formally applying integration by
parts:
find $\bu\in[L^2(\Omega)]^3$ such that
\begin{equation}\label{eq:weak}
\big(\bu,\ \eps\nabla\varphi+\nabla\times\bpsi\big)
=\langle\chi,\bpsi\rangle_\Gamma-(f,\varphi)+(\bg,\bpsi)
+\sum_{i=1}^{J}\alpha_i\,\varphi\big|_{\Gamma_i}
\end{equation}
for all $(\varphi,\bpsi)$ in a suitable test space (with $\varphi$ of
zero trace on $\Gamma_0$ and constant trace on each internal component
$\Gamma_i$; cf.\ the space $H^1_{0c}(\Omega)$ of \cite{LW2026}). The terms
involving $\nabla\varphi$ and $\nabla\times\bpsi$ motivate the
introduction of the weak gradient and weak curl operators and of the
two dual variables $\lambda$ and $\bq$; see \cite{LW2026,WangWang2016}
for details. On domains with $J\ge1$ internal boundary components, the
flux constants $\alpha_i$ enter the formulation through the last term
of \eqref{eq:weak}.

\section{The simplified PDWG scheme}\label{sec:scheme}

\subsection{Finite element spaces}

Let $\bT$ be a shape-regular partition of $\Omega$ into polyhedra
(tetrahedra, hexahedra or hexagonal prisms in this paper), and let
$\bE$ be the set of all faces in $\bT$. For each $T\in\bT$, denote by
$h_T$ its diameter and set $h=\max_{T\in\bT}h_T$. On each face
$F\subset\partial T$ let $\bn_F$ be a prescribed unit normal and let
$\{\btau_{1,F},\btau_{2,F}\}$ be an orthonormal tangential frame on
$F$.

We employ the lowest-order ($k=0$) spaces of \cite{LW2026} without the
slack component:
\begin{align*}
M_h&=\big\{\lambda=\{\lambda_0,\lambda_b\}:\
\lambda_0|_T\in P_0(T),\ \lambda_b|_F\in P_0(F),\\
&\qquad \ \lambda_b|_{\Gamma_0}=0,\, \lambda_b|_{\Gamma_i}=\gamma_i\in \mathbb{R}, \ i=1,\ldots, J\big\},\\
V_h&=\big\{\bq=\{\bq_0,\bq_b\}:\
\bq_0|_T\in[P_0(T)]^3,\ \bq_b|_F\in[P_0(F)]^3,\ \bq_b\cdot\bn_F=0\big\},\\
U_h&=\big\{\bv:\ \bv|_T\in[P_0(T)]^3\big\}.
\end{align*}
The two tangential components of $\bq_b$ on each face are the
coefficients in the frame $\{\btau_{1,F},\btau_{2,F}\}$, so that
$V_h$ has $3N_T+2N_F$ degrees of freedom, $M_h$ has $N_T+N_F$, and
$U_h$ has $3N_T$; the total local number of unknowns of the simplified
scheme is
\begin{equation}\label{eq:ndof}
N_{\rm dof}=7N_T+3N_F,
\end{equation}
compared with $8N_T+4N_F$ for the original scheme of \cite{LW2026}.
On the boundary the scalar trace is further restricted:
$\lambda_b=0$ on $\Gamma_0$, and on each internal boundary component
$\Gamma_i$ the trace $\lambda_b|_{\Gamma_i}$ is a single global
constant degree of freedom, realized in the implementation by the
algebraic multipliers of Section~\ref{sec:flux}. The counts above and
\eqref{eq:ndof} refer to the full spaces before this boundary
reduction, which affects only boundary-face degrees of freedom.

\subsection{Weak operators and the scheme}

The weak gradient $\gradw\varphi$ and the weak curl $\curl_w\bpsi$ of
$\varphi=\{\varphi_0,\varphi_b\}$ and $\bpsi=\{\bpsi_0,\bpsi_b\}$ are
defined element by element as the unique $[P_0(T)]^3$ functions
satisfying
\begin{align}
(\gradw\varphi,\bxi)_T
&=-(\varphi_0,\dvv\bxi)_T+\langle\varphi_b,\bxi\cdot\bn\rangle_{\partial T},
&&\forall\bxi\in[P_0(T)]^3,\label{eq:weakgrad}\\
(\curl_w\bpsi,\btheta)_T
&=(\bpsi_0,\curl\btheta)_T
-\langle\bpsi_b\times\bn,\btheta\rangle_{\partial T},
&&\forall\btheta\in[P_0(T)]^3,\label{eq:weakcurl}
\end{align}
where the test space $[P_0(T)]^3$ uses the same polynomial degree as
the approximating spaces, as in (26)--(27) of \cite{LW2026}. At order
$k=0$ both
operators admit the explicit expressions
\begin{equation}\label{eq:weakop0}
\begin{aligned}
\gradw\{\varphi_0,\varphi_b\}\Big|_T
&=\frac{1}{|T|}\sum_{F\subset\partial T}\varphi_b|_F\,|F|\,\bn_F,\\
\curl_w\{\bpsi_0,\bpsi_b\}\Big|_T
&=-\frac{1}{|T|}\sum_{F\subset\partial T}|F|\,\bpsi_b|_F\times\bn_F ,
\end{aligned}
\end{equation}
where $|F|$ is the area of $F$ and $\bn_F$ points out of $T$.

\begin{definition}[Simplified PDWG scheme]
Find $\bu_h\in U_h$ and $(\lambda_h,\bq_h)\in M_h\times V_h$  such that
\begin{align}
s(\lambda_h,\bq_h;\varphi,\bpsi)+b(\bu_h;\varphi,\bpsi)
&=G(\varphi,\bpsi)
&&\forall(\varphi,\bpsi)\in M_h\times V_h,\label{eq:scheme1}\\
b(\bv;\lambda_h,\bq_h)&=0
&&\forall\bv\in U_h,\label{eq:scheme2}
\end{align}
where
\begin{align}
s(\lambda,\bq;\varphi,\bpsi)
&=\sum_{T\in\bT}h_T^{-1}\Big(
\langle\lambda_0-\lambda_b,\varphi_0-\varphi_b\rangle_{\partial T}\label{eq:stab}\\
&\qquad+\langle(\bq_0-\bq_b)\times\bn,(\bpsi_0-\bpsi_b)\times\bn\rangle_{\partial T}
\Big),\notag\\
b(\bv;\varphi,\bpsi)
&=\big(\bv,\ \eps\gradw\varphi+\curl_w\bpsi\big),\label{eq:bform}\\
G(\varphi,\bpsi)
&=(\bg,\bpsi_0)-(f,\varphi_0)\label{eq:Gform}\\
&\quad+\langle\chi,\bpsi_b\rangle_\Gamma
+\sum_{i=1}^{J}\alpha_i\,\varphi_b\big|_{\Gamma_i}.\notag
\end{align}
\end{definition}

Compared with scheme (29) of \cite{LW2026}, the unknown $\bs$ and the
augmentation involving the weak divergence of $\bq$ have been removed;
everything else is unchanged. In particular the bilinear forms
$s(\cdot;\cdot)$ and $b(\cdot;\cdot)$ and the functional $G(\cdot)$
coincide with their counterparts in \cite{LW2026} when restricted to
$M_h\times V_h$.

\subsection{Null space of the coefficient matrix}

Let $K\in\R^{N\times N}$ be the coefficient
matrix of \eqref{eq:scheme1}--\eqref{eq:scheme2} after the Dirichlet
conditions on $\lambda_b$ and the tangential components have been
assembled (Section~\ref{sec:implementation}). Unlike the original
scheme of \cite{LW2026}, the matrix $K$ is singular: the stabilizer
\eqref{eq:stab} controls only the differences $\lambda_0-\lambda_b$
and $(\bq_0-\bq_b)\times\bn$, so that gradient-type weak modes of the
form $\bq=\{\nabla r,\bn\times(\nabla r\times\bn)|_{\bE}\}$ generate a nontrivial kernel. The next
lemma shows that this kernel is harmless for the primal variable.

\begin{lemma}\label{lem:kernel}
Assume that the mesh is face-connected, that $\eps$ is a symmetric
positive definite matrix that is constant on each element, and that
the face-adjacency graph of the connected constant-$\eps$ regions
contains at least one region whose boundary faces on $\Gamma$ have
non-parallel unit normals. Let $(\lambda,\bq,\bu)\in\R^{N}$ be a null vector of the homogeneous
system associated with \eqref{eq:scheme1}--\eqref{eq:scheme2}; i.e.
\begin{align}
s(\lambda,\bq;\varphi,\bpsi)+b(\bu;\varphi,\bpsi)&=0
&&\forall(\varphi,\bpsi)\in M_h\times V_h,\label{eq:null1}\\
b(\bv;\lambda,\bq)&=0 &&\forall\bv\in U_h.\label{eq:null2}
\end{align}
Then $\bu\equiv \mathbf{0}$ and $\lambda\equiv 0$.
\end{lemma}

\begin{proof}
We work throughout with globally assembled test functions: on an
interior face the boundary degrees of freedom $\varphi_b$ and
$\bpsi_b$ are \emph{single} unknowns shared by the two adjacent
elements, and every choice made below is a legitimate element of
$M_h\times V_h$. The geometric assumption on $\eps$ is immediate in the experiments of Section~\ref{sec:numerical}, where
$\eps$ is globally constant so that there is a single region whose
boundary faces are those of the closed polyhedral boundary
$\Gamma$.

Testing \eqref{eq:null1} with $(\varphi,\bpsi)=(\lambda,\bq)$ and
using \eqref{eq:null2} with $\bv=\bu$ gives
\[
0=s(\lambda,\bq;\lambda,\bq)+b(\bu;\lambda,\bq)
=s(\lambda,\bq;\lambda,\bq).
\]
Since the stabilizer \eqref{eq:stab} is a sum of nonnegative face
terms, $\lambda_0=\lambda_b$ and
$(\bq_0-\bq_b)\times\bn=0$ on every face; i.e. $\lambda$ and $\bq$ are
weakly continuous. Consequently, $s(\lambda,\bq;\varphi,\bpsi)=0$ for all
$(\varphi,\bpsi)\in M_h\times V_h$, and \eqref{eq:null1} reduces to
\begin{equation}\label{eq:buorth}
\big(\bu,\ \eps\gradw\varphi+\curl_w\bpsi\big)=0
\qquad\forall(\varphi,\bpsi)\in M_h\times V_h.
\end{equation}

\emph{Step 1: the tangential trace $\bn\times\bu$ is single-valued.}
Let $F=\partial T^{+}\cap\partial T^{-}$ be an interior face, with
the prescribed normal $\bn_F$ pointing out of $T^{-}$. Choose
$\bpsi=\{\mathbf 0,\bpsi_b\}$ with $\bpsi_b=\btau$ on $F$ and zero on
all other faces, where $\btau$ is any constant vector tangent to $F$.
By \eqref{eq:weakop0}, $\curl_w\bpsi$ is supported on $T^{\pm}$ and
\eqref{eq:buorth} gives
\[
\begin{aligned}
0=(\bu,\curl_w\bpsi)
&=-|F|\,\bu|_{T^{-}}\cdot(\btau\times\bn_F)
-|F|\,\bu|_{T^{+}}\cdot\big(\btau\times(-\bn_F)\big)\\
&=-|F|\,\btau\cdot\big(\bn_F\times(\bu|_{T^{-}}-\bu|_{T^{+}})\big).
\end{aligned}
\]
Since $\btau$ is arbitrary in the two-dimensional tangent plane,
$\bn_F\times\bu$ is single-valued on $F$. The same choice is
admissible on a boundary face $F\subset\Gamma$, because the
tangential components of $\bpsi_b$ on $\Gamma$ are free test degrees
of freedom (the data $\chi$ enter only through the load, cf.\
Section~\ref{sec:implementation}); it yields $\bn\times\bu=\mathbf 0$
on $\Gamma$. Hence $\bu\in H(\curl;\Omega)$ with
$\curl\bu=\mathbf 0$, since $\bu$ is piecewise constant.

\emph{Step 2: the $\eps$-weighted normal component
$(\eps\bu)\cdot\bn_F$ is single-valued.} Choose
$\varphi=\{0,\varphi_b\}$ with $\varphi_b=1$ on an interior face $F$
and zero elsewhere. Since $\eps$ is symmetric and constant on
$T^{\pm}$, \eqref{eq:weakop0} and \eqref{eq:buorth} give
\[
0=(\bu,\eps\gradw\varphi)=(\eps\bu,\gradw\varphi)
=|F|\,(\eps\bu)|_{T^{-}}\cdot\bn_F
-|F|\,(\eps\bu)|_{T^{+}}\cdot\bn_F,
\]
so $(\eps\bu)\cdot\bn_F$ is single-valued on every interior face.
Consequently $\eps\bu\in H(\dvv;\Omega)$, i.e.\
$\bu\in H(\dvv_\eps;\Omega)$, and $\dvv(\eps\bu)=0$.

\emph{Step 3: $\bu=\mathbf 0$ (regionwise constancy, boundary
anchoring, interface propagation).} On an interior face across which
$\eps$ takes the same value, Steps 1--2 force
$\bu|_{T^{-}}=\bu|_{T^{+}}$: the difference
$\mathbf{d}=\bu|_{T^{-}}-\bu|_{T^{+}}$ is parallel to $\bn_F$ by
Step~1, and $\bn_F\cdot\eps\mathbf{d}=0$ by Step~2, hence
$\mathbf{d}=\mathbf 0$ because $\eps$ is positive definite. By
definition of the constant-$\eps$ regions as connected components of
the same-coefficient face-adjacency graph, $\bu$ is therefore a
constant vector on every such region $R$.

\emph{Boundary anchoring.} Let $R$ be a constant-$\eps$ region whose
boundary faces on $\Gamma$ have non-parallel unit normals. By
Step~1 the constant vector $\bu|_R$ satisfies
$\bn\times\bu|_R=\mathbf 0$ on every such face, i.e.\ $\bu|_R$ is
parallel to each of these normals; two non-parallel normals therefore
force $\bu|_R=\mathbf 0$.

\emph{Interface propagation.} Suppose $\bu=\mathbf 0$ on a
constant-$\eps$ region $R^{-}$ and let $F$ be an interface between
$R^{-}$ and a neighboring constant-$\eps$ region $R^{+}$ (across
which $\eps$ may jump). Step~1 gives
$\bn_F\times\bu|_{R^{+}}=\bn_F\times\bu|_{R^{-}}=\mathbf 0$, so
$\bu|_{R^{+}}=c\,\bn_F$ for some scalar $c$; Step~2 gives
$\bn_F\cdot\eps\bu|_{R^{+}}=\bn_F\cdot\eps\bu|_{R^{-}}=0$, so
$c\,\bn_F^{T}\eps|_{R^{+}}\bn_F=0$, and the positive definiteness of
$\eps$ yields $c=0$, i.e.\ $\bu=\mathbf 0$ on $R^{+}$. Starting from
an anchored region and proceeding along the face-adjacency graph of
the constant-$\eps$ regions, which is connected because the mesh is
face-connected, every region is reached. Thus $\bu\equiv \mathbf 0$ in
$\Omega$. The proof of $\lambda\equiv 0$ can be given by using the same argument illustrated for $\lambda_h$ in Theorem 4 of \cite{LW2026}.
\qed
\end{proof}

Since $K$ is singular, the algebraic system $KX=b$ admits a solution
only if the right-hand side is orthogonal to the kernel. For the
original scheme of \cite{LW2026} this question does not arise because
the coefficient matrix is nonsingular; for the simplified scheme it is
settled by the following lemma.

\begin{lemma}[compatibility]\label{lem:compat}
Let $\bu\in H(\curl;\Omega)\cap H(\dvv_\eps;\Omega)$ be the solution
of \eqref{eq:dc} and let the right-hand side $b$ of $KX=b$ be
assembled from \eqref{eq:Gform} with $f$, $\bg$, $\chi$ and
$\alpha_i$ evaluated exactly. Then
\begin{equation}\label{eq:compatK}
G(\lambda^*,\bq^*)=0
\qquad\forall\,(\lambda^*,\bq^*,\bu^*)\in\ker K,
\end{equation}
i.e.\ $b\perp\ker K$, so $KX=b$ is consistent and has at least one
solution; by Lemma~\ref{lem:kernel} all solutions share the same
$\bu$-component.
\end{lemma}

\begin{proof}
Let $(\lambda^*,\bq^*,\bu^*)\in\ker K$. The argument at the
beginning of the proof of Lemma~\ref{lem:kernel} shows that
$(\lambda^*,\bq^*)$ is weakly continuous:
\begin{equation}\label{eq:weakcont}
\lambda^*_0=\lambda^*_b,\qquad
(\bq^*_0-\bq^*_b)\times\bn=0\qquad\text{on every face.}
\end{equation}
We show that $G$ vanishes on every pair satisfying
\eqref{eq:weakcont}. By Lemma~\ref{lem:kernel} the kernel vector
satisfies $\lambda^*\equiv0$ and $\bu^*=\mathbf 0$, so the first and
last terms of $G(\lambda^*,\bq^*)$ in \eqref{eq:Gform} vanish
identically and only the $\bq^*$-terms require an argument. For the
remaining $\bq^*$-terms, since $\bu\in H(\curl;\Omega)$,
\[
(\bg,\bq^*_0)
=\sum_{T\in\bT}\bq^*_0|_T\cdot\int_T\curl\bu\,dx
=\sum_{T\in\bT}\bq^*_0|_T\cdot\langle\bn\times\bu,1\rangle_{\partial T}.
\]
On an interior face $F$ the two adjacent values $\bq^*_0|_{T^{\pm}}$
differ by a vector parallel to $\bn_F$, by \eqref{eq:weakcont}
(because the face degree of freedom $\bq^*_b$ is single-valued on
$F$), whereas $\bn_F\times\bu$ is tangential to $F$ and
single-valued; the interior contributions therefore cancel. On a boundary face,
$\bq^*_0$ and $\bq^*_b$ have the same tangential part, again by
\eqref{eq:weakcont}, and $\bn\times\bu$ is tangential to the face, so
the boundary contributions add up to
$\langle\bq^*_b,\bn\times\bu\rangle_\Gamma
=-\langle\chi,\bq^*_b\rangle_\Gamma$, since
$\chi=\bu\times\bn=-\bn\times\bu$. Hence
\begin{equation}\label{eq:gterm}
(\bg,\bq^*_0)+\langle\chi,\bq^*_b\rangle_\Gamma=0.
\end{equation}
Combining the vanishing of the $\lambda^*$-terms with \eqref{eq:gterm} gives
$G(\lambda^*,\bq^*)=0$, which is \eqref{eq:compatK}. \qed
\end{proof}

By Lemma~\ref{lem:compat} the exactly assembled system $KX=b$ is
consistent, so its solution set is the nonempty affine space
$X^*+\ker K$ with $\ker K\subset\{(\lambda,\bq,\bu):\bu=\mathbf0, \lambda=0\}$,
and all solutions share the same $\lambda$- and $\bu$-component by
Lemma~\ref{lem:kernel}. When the data are integrated numerically,
the assembled right-hand side is only approximately compatible: the
face-center sampling of $\chi$ and the quadrature of the volume terms
introduce a perturbation that need not be orthogonal to $\ker K$
(\S\ref{sec:solverstat}), and the system becomes slightly
inconsistent. Every least-squares solution of $KX=b$, and in
particular the minimum-norm solution $X=K^\dagger b$ computed by the
Moore--Penrose pseudoinverse, nevertheless has the same, uniquely
determined $\bu$-component, because the difference of any two
least-squares solutions lies in $\ker K$ (a standard consequence of
the normal equations). In our implementation the
system is solved by a dense pseudoinverse for $N\le 3\times10^3$ and
by the LSMR iteration \cite{FongSaunders2011} with tolerance
$10^{-12}$ otherwise; both return the uniquely determined primal
component of the exact discrete solution when the assembled system is
consistent, or of a least-squares solution when it is inconsistent.

A few remarks on the choice of solver are in order, since $K$ is
symmetric, indefinite and singular. The conjugate gradient method is
not applicable, and a direct factorization of a singular indefinite
matrix is unreliable: pivoting may break down, and even when it
succeeds the returned vector contains arbitrary components along the
kernel \cite{BenziGolubLiesen2005}. Krylov subspace methods behave
much better on such systems. In exact arithmetic the LSMR iterates
remain in $\mathrm{range}(K^{T})=\mathrm{range}(K)\perp\ker K$, and
for a consistent singular system LSMR converges to the minimum-norm
solution $K^{\dagger}b$ \cite{FongSaunders2011}; the kernel is
therefore never excited by the iteration. For a slightly
inconsistent system the iterates still converge to a least-squares
solution, and the $\bu$-component is unaffected.

The small inconsistency alluded to above is a quadrature effect, not
a modelling one. In the analysis above, ``exact assembly'' means
that the integrals of $f$ and $\mathbf{g}$ against the piecewise-constant
test functions are evaluated as defined; in the implementation these
integrals are computed with quadrature rules whose induced
compatibility error is negligible compared with the discretization
error. Concretely, the face-center sampling of $\chi$ and the
quadrature of the volume terms perturb $b$ by a vector $\delta b$
that need not be orthogonal to $\ker K$. This perturbation only
adds a component along the kernel to the residual $b-KX$: the
numerical experiments of \S\ref{sec:solverstat} confirm that the
unsatisfied residual lies entirely in this numerical kernel, that the
$\bu$-component of the computed solution agrees with the exact
discrete solution to a great accuracy, and that tightening the solver
tolerance by four orders of magnitude changes the computed $\bu$ by
no more than $8.4\times10^{-10}$. The reported errors are therefore
insensitive to the perturbation.

\begin{remark}\label{rem:pinning}
For the boundary-pinned matrix the kernel admits the exact algebraic
description
\begin{equation}\label{eq:kerdesc}
\ker K=\big\{(0,\bq,\mathbf 0):\ (\bq_0-\bq_b)\times\bn=0
\ \text{and}\ \curl_w\bq=\mathbf 0\big\},
\end{equation}
with the two conditions holding on every face and on every element,
respectively.
Indeed, every kernel vector satisfies $s(\lambda,\bq;\lambda,\bq)=0$,
which forces $\lambda_0=\lambda_b$ on every face; since
$\lambda_b=0$ on the pinned boundary faces and the mesh is
face-connected, $\lambda$ then vanishes identically---in particular
the boundary pinning removes the constant mode of $\lambda$. With
$\lambda=0$ and $\bu=\mathbf 0$ (Lemma~\ref{lem:kernel}), the two
conditions in \eqref{eq:kerdesc} are exactly
$s(0,\bq;\cdot)=0$ and $b(\bv;0,\bq)=0$, and any $\bq$ satisfying
them gives a kernel vector. Whether all admissible $\bq$-modes are of
the gradient type $\{\nabla r,\bn\times(\nabla r\times\bn)|_{\bE}\}$
(for instance with $r$ continuous and piecewise linear, so that the
tangential trace is single-valued on every face) is a discrete de~Rham
property that is not needed in this paper; the numerically computed
kernels are examined in \S\ref{sec:solverstat}. The remaining kernel
is left untreated, and no constraint of any kind is imposed on
$\bu$. Note that fixing a component of $\bu$ ``as a safeguard'' would
\emph{not} be legitimate: Lemma~\ref{lem:kernel} only asserts that
solution \emph{differences} have a zero $\lambda$ and $\bu$-component, so
constraining $\bu$ would change the solution set of the consistent
system and pollute the approximation whenever the exact solution does
not satisfy the constraint. The minimum-norm/least-squares solvers
described above resolve the remaining kernel implicitly and return
the uniquely determined $\bu$-component.
\end{remark}

\subsection{Enforcement of the flux constraints on $\Gamma_i$}
\label{sec:flux}

On each internal boundary component $\Gamma_i$ the trace
$\lambda_b|_{\Gamma_i}=\gamma_i$ is a single global constant degree
of freedom, which plays the role of a Lagrange multiplier for the
flux constraint
$\langle\eps\bu\cdot\bn_i,1\rangle_{\Gamma_i}=\alpha_i$: the
constraint is thereby relaxed and imposed in weak form. Indeed,
testing \eqref{eq:scheme1} with $\varphi=\{0,\varphi_b\}$, where
$\varphi_b\equiv1$ on $\Gamma_i$ and $\varphi_b=0$ elsewhere, and
with $\bpsi=\mathbf 0$, gives $\gradw\varphi|_T=|F|\bn_F/|T|$ on the
element $T$ adjacent to each $F\subset\Gamma_i$ and zero elsewhere;
the $b$-form contributes
$\sum_{F\subset\Gamma_i}|F|\,(\eps\bu_h)\cdot\bn_F$, the stabilizer
contributes
$\sum_{F\subset\Gamma_i}h_T^{-1}|F|\,(\lambda_b-\lambda_0)|_F$, and
$G(\varphi,\mathbf 0)=\alpha_i$. The scalar equation associated with
the unknown constant $\gamma_i$ is therefore the discrete flux
condition
\begin{equation}\label{eq:fluxdisc}
\sum_{F\subset\Gamma_i}|F|\Big((\eps\bu_h)\cdot\bn_F
+h_T^{-1}(\lambda_b-\lambda_0)\Big)=\alpha_i,
\end{equation}
i.e. the flux constraint tested against $\varphi_b\equiv1$ on
$\Gamma_i$. This replaces the post-processing of
$\bs_b|_{\Gamma_i}$ used in \cite{CDTW2022}.

For the algebraic realization it is convenient to keep the per-face
traces $\lambda_b|_F$, $F\subset\Gamma_i$, as independent degrees of
freedom and to enforce the shared constant through auxiliary
multipliers, so that no element matrix is modified. For each
component $\Gamma_i$ introduce one multiplier $\nu_F$ per face
$F\subset\Gamma_i$ and one scalar $\mu_i$, and collect the face
areas in $a=(|F|)_{F\subset\Gamma_i}$. The scheme is then solved in
the augmented form
\begin{equation}\label{eq:augmented}
\begin{bmatrix} K & M\\ M^{T} & M_D\end{bmatrix}
\begin{bmatrix}X\\ y\end{bmatrix}
=\begin{bmatrix} b\\ \hat\alpha\end{bmatrix},
\end{equation}
where, component by component, $M$ has one column per face
$F\subset\Gamma_i$ with the single entry $|F|$ at the
$\lambda_b$-position of $F$ plus one zero column, $M_D$ is the
symmetric block
$\left[\begin{smallmatrix}0&-a\\-a^{T}&0\end{smallmatrix}\right]$,
$y=(\nu_F,\mu_i)$, and $\hat\alpha$ has the entry $\alpha_i$ in the
last row of the block and zeros elsewhere. The constraint rows
$M^{T}X+M_Dy=\hat\alpha$ enforce $\lambda_b|_F=\mu_i$ on every
$F\subset\Gamma_i$ together with
$\sum_{F\subset\Gamma_i}|F|\,\nu_F=-\alpha_i$; eliminating the
multipliers $\nu_F$ recovers exactly the condensed formulation above,
i.e. the shared trace $\lambda_b|_{\Gamma_i}=\mu_i$ subject to
\eqref{eq:fluxdisc}. The augmented system \eqref{eq:augmented} is
again solved by the pseudoinverse or by LSMR.

Lemmas~\ref{lem:kernel} and~\ref{lem:compat} carry over as follows.
For a kernel vector $(X,y)$ of the augmented matrix, the $U_h$-block
rows give $b(\bv;\lambda,\bq)=0$ for all $\bv\in U_h$ as before, and
the constraint rows read $M^{T}X=-M_Dy$. Testing the first block row
against $X$ then gives $X^{T}KX=-X^{T}My=y^{T}M_Dy=0$, since $M_D$ is
symmetric and
$y^{T}M_Dy=-2\sum_i\mu_i\sum_{F\subset\Gamma_i}|F|\,\nu_F=0$ by the
last constraint row of each component; with
$b(\bu;\lambda,\bq)=0$ this yields $X^{T}KX=s(\lambda,\bq;\lambda,\bq)=0$,
so Steps 1--3 of the proof of Lemma~\ref{lem:kernel} apply verbatim
and give $\bu=\mathbf 0$ and $\lambda_0=\lambda_b$ on every face,
while the constraint rows give $\lambda_b|_F=\mu_i$ on
$F\subset\Gamma_i$. The $\lambda_b$-row of $KX+My=0$ on such a face
then reduces to $|F|\nu_F=0$, so $\nu=0$; finally $\lambda$ is
constant across the face-connected mesh and vanishes identically by
the pinning on $\Gamma_0$ as in Remark~\ref{rem:pinning}, whence also
$\mu_i=0$. Hence every kernel vector has the form
$(0,\bq,\mathbf 0;\,0)$ with $\bq$ as in \eqref{eq:kerdesc}, and the
load is orthogonal to it: $G(0,\bq)=0$ by \eqref{eq:gterm}, and the
$\hat\alpha$-components pair with $y=\mathbf 0$.

Combined with Lemma~\ref{lem:compat}, the simplified scheme is
solvable for compatible data and the $\bu$-component of the solution
is unique. This matches the existence and uniqueness conclusion of
\cite{LW2026} for the original scheme, although the proof strategy is
different: the coefficient matrix of the simplified scheme is
singular, so solvability is established through the kernel analysis of
Lemma~\ref{lem:kernel} and the compatibility of Lemma~\ref{lem:compat}
rather than through an inf--sup argument for a nonsingular
saddle-point system.

\section{Error analysis}\label{sec:error}

We now show that the simplified scheme
\eqref{eq:scheme1}--\eqref{eq:scheme2} admits the same a priori error
estimate as the original PDWG scheme of \cite{LW2026}. The analysis
follows the framework of Sections~6--7 of \cite{LW2026} and is in fact
shorter: the exact slack variable of the original formulation vanishes
identically, so that all terms involving $\bs$ in the error equations
of \cite{LW2026} simply disappear. Throughout this section we assume
that $\eps$ is a constant symmetric positive definite tensor on each
element $T\in\bT$.

For each $T\in\bT$ let $Q_0$ and $\bQ_0$ denote the $L^2$ projections
onto $P_0(T)$ and $[P_0(T)]^3$, respectively; on each face $F$ let
$Q_b$ and $\bQ_b$ denote the $L^2$ projections onto $P_0(F)$ and onto
the tangential trace space $\{\bv\in[P_0(F)]^3:\bv\cdot\bn_F=0\}$.
Write $Q_h\varphi=\{Q_0\varphi,Q_b\varphi\}$ and
$\bQ_h\bpsi=\{\bQ_0\bpsi,\bQ_b\bpsi\}$ for the corresponding
projections into $M_h$ and $V_h$. At the lowest order $k=0$ the weak
operators \eqref{eq:weakgrad}--\eqref{eq:weakcurl} satisfy the
commutation identities
\begin{equation}\label{eq:commute}
\gradw(Q_h\varphi)=\bQ_0(\nabla\varphi),\qquad
\curl_w(\bQ_h\bpsi)=\bQ_0(\curl\bpsi)
\end{equation}
(cf. (33)--(34) of \cite{LW2026}).

The exact dual variables of the weak formulation \eqref{eq:weak}
vanish: $\lambda=0$, and $\bq$ is non-unique and may be taken as
$\bq=\mathbf0$ (see \cite{LW2026}). Define the error functions
\begin{equation}\label{eq:errfun}
\be_{\bu}=\bQ_0\bu-\bu_h,\qquad
e_\lambda=Q_h\lambda-\lambda_h=-\lambda_h,\qquad
\be_{\bq}=\bQ_h\bq-\bq_h=-\bq_h.
\end{equation}

\begin{lemma}[Error equations]\label{lem:erreq}
The error functions \eqref{eq:errfun} satisfy
\begin{align}
s(e_\lambda,\be_{\bq};\varphi,\bpsi)+b(\be_{\bu};\varphi,\bpsi)
&=\ell_{\bu}(\varphi,\bpsi)
&&\forall(\varphi,\bpsi)\in M_h\times V_h,\label{eq:err1}\\
b(\bv;e_\lambda,\be_{\bq})&=0
&&\forall\bv\in U_h,\label{eq:err2}
\end{align}
where
\begin{equation}\label{eq:ell}
\ell_{\bu}(\varphi,\bpsi)=\sum_{T\in\bT}
\langle\bu-\bQ_0\bu,\ \eps\bn(\varphi_0-\varphi_b)
+(\bpsi_b-\bpsi_0)\times\bn\rangle_{\partial T}.
\end{equation}
\end{lemma}

\begin{proof}
By the definition \eqref{eq:weakgrad}--\eqref{eq:weakcurl} of the weak
operators, integration by parts, and the equations and boundary
conditions in \eqref{eq:dc}, the consistency computation (46)--(47) of
\cite{LW2026}---with the slack term omitted, since the exact slack
variable vanishes---gives
\[
b(\bQ_0\bu;\varphi,\bpsi)=G(\varphi,\bpsi)+\ell_{\bu}(\varphi,\bpsi)
\qquad\forall(\varphi,\bpsi)\in M_h\times V_h.
\]
Subtracting \eqref{eq:scheme1} and using
$s(Q_h\lambda,\bQ_h\bq;\cdot)=s(0,\mathbf0;\cdot)=0$ yields
\eqref{eq:err1}. Equation \eqref{eq:err2} is a restatement of
\eqref{eq:scheme2}, as $(\lambda,\bq)=(0,\mathbf0)$. \qed
\end{proof}

Introduce the semi-norm
\begin{equation}\label{eq:triple}
\vertiii{(\lambda,\bq)}^2=s(\lambda,\bq;\lambda,\bq),
\qquad(\lambda,\bq)\in M_h\times V_h.
\end{equation}

\begin{lemma}\label{lem:stabest}
Assume $\bu\in[H^\theta(\Omega)]^3$ for some $\theta\in(1/2,1]$. Then
\begin{equation}\label{eq:stabest}
\vertiii{(e_\lambda,\be_{\bq})}\le C h^{\theta}\,\|\bu\|_\theta.
\end{equation}
\end{lemma}

\begin{proof}
Testing \eqref{eq:err1} with $(\varphi,\bpsi)=(e_\lambda,\be_{\bq})$
and \eqref{eq:err2} with $\bv=\be_{\bu}$, and subtracting, yields
\[
\vertiii{(e_\lambda,\be_{\bq})}^2=\ell_{\bu}(e_\lambda,\be_{\bq}).
\]
By the Cauchy--Schwarz inequality, the trace inequality, and the
standard projection estimate
$\sum_{T\in\bT}h_T\|\bu-\bQ_0\bu\|_{\partial T}^2
\le Ch^{2\theta}\|\bu\|_\theta^2$ (see \cite{LW2026}),
\[
\ell_{\bu}(e_\lambda,\be_{\bq})
\le C\Big(\sum_{T\in\bT}h_T\|\bu-\bQ_0\bu\|_{\partial T}^2\Big)^{1/2}
\vertiii{(e_\lambda,\be_{\bq})}
\le Ch^\theta\|\bu\|_\theta\,\vertiii{(e_\lambda,\be_{\bq})},
\]
which proves \eqref{eq:stabest}. \qed
\end{proof}

For the estimate of $\be_{\bu}$ we use the Helmholtz decomposition as
in \cite{LW2026}: every $\bw\in[L^2(\Omega)]^3$ admits
\begin{equation}\label{eq:helmholtz}
\bw=\eps^{-1}\curl\widetilde\bpsi+\nabla\widetilde\varphi,
\end{equation}
with $\widetilde\varphi\in H^1(\Omega)$,
$\widetilde\varphi|_{\Gamma_0}=0$, $\widetilde\varphi|_{\Gamma_i}$
constant for $i=1,\dots,J$, and $\widetilde\bpsi\in
H(\curl;\Omega)\cap H(\dvv;\Omega)$ with $\dvv\widetilde\bpsi=0$ and
$\widetilde\bpsi\cdot\bn=0$ on $\Gamma$. We assume the following
$H^\alpha$-regularity of the decomposition \eqref{eq:helmholtz} for
some $\alpha\in(1/2,1]$:
\begin{equation}\label{eq:reg}
\|\widetilde\bpsi\|_\alpha+\|\widetilde\varphi\|_\alpha
\le C\|\bw\|_0 .
\end{equation}

\begin{theorem}\label{thm:uerr}
Let $\bu\in[H^\theta(\Omega)]^3$, $\theta\in(1/2,1]$, be the exact
solution of \eqref{eq:dc}, and let $\bu_h$ be the $\bu$-component of
any solution of the simplified scheme
\eqref{eq:scheme1}--\eqref{eq:scheme2}. Under the regularity assumption
\eqref{eq:reg},
\begin{equation}\label{eq:uerr}
\|\eps^{1/2}(\bu-\bu_h)\|
\le C h^{\theta+\alpha-1}\,\|\bu\|_\theta .
\end{equation}
In particular, the convergence is of optimal order $O(h)$ for
$\bu\in[H^1(\Omega)]^3$ when the Helmholtz decomposition is
$H^1$-regular $(\alpha=1)$.
\end{theorem}

\begin{proof}
Apply \eqref{eq:helmholtz} to $\bw=\be_{\bu}$:
$\be_{\bu}=\eps^{-1}\curl\widetilde\bpsi+\nabla\widetilde\varphi$.
Testing \eqref{eq:err1} with
$(\varphi,\bpsi)=(Q_h\widetilde\varphi,\bQ_h\widetilde\bpsi)$ and
using the commutation identities \eqref{eq:commute}, the elementwise
constancy of $\eps$, and $\be_{\bu}\in U_h$, we obtain
\[
\begin{aligned}
b(\be_{\bu};Q_h\widetilde\varphi,\bQ_h\widetilde\bpsi)
&=\big(\be_{\bu},\ \eps\gradw(Q_h\widetilde\varphi)
+\curl_w(\bQ_h\widetilde\bpsi)\big)\\
&=\big(\be_{\bu},\ \eps\nabla\widetilde\varphi
+\curl\widetilde\bpsi\big)
=\big(\be_{\bu},\ \eps\be_{\bu}\big)
=\|\eps^{1/2}\be_{\bu}\|^2 .
\end{aligned}
\]
Hence, by \eqref{eq:err1},
\begin{equation}\label{eq:key}
\|\eps^{1/2}\be_{\bu}\|^2
=\ell_{\bu}(Q_h\widetilde\varphi,\bQ_h\widetilde\bpsi)
-s(e_\lambda,\be_{\bq};Q_h\widetilde\varphi,\bQ_h\widetilde\bpsi).
\end{equation}
The standard projection estimates (cf. Section~7 of \cite{LW2026})
give
\[
\Big(\sum_{T\in\bT}h_T^{-1}\Big(
\|Q_0\widetilde\varphi-Q_b\widetilde\varphi\|_{\partial T}^2
+\|(\bQ_0\widetilde\bpsi-\bQ_b\widetilde\bpsi)\times\bn
\|_{\partial T}^2\Big)\Big)^{1/2}
\le Ch^{\alpha-1}\big(\|\widetilde\varphi\|_\alpha
+\|\widetilde\bpsi\|_\alpha\big),
\]
so that, by the Cauchy--Schwarz inequality, the projection estimate
for $\bu-\bQ_0\bu$, and Lemma~\ref{lem:stabest},
\[
\|\eps^{1/2}\be_{\bu}\|^2
\le C h^{\theta+\alpha-1}\|\bu\|_\theta\,
\big(\|\widetilde\varphi\|_\alpha+\|\widetilde\bpsi\|_\alpha\big)
\le C h^{\theta+\alpha-1}\|\bu\|_\theta\,\|\be_{\bu}\|_0 ,
\]
where \eqref{eq:reg} was used in the last step. Since
$\|\be_{\bu}\|_0\le C\|\eps^{1/2}\be_{\bu}\|$ by the uniform
positivity of $\eps$, we arrive at
$\|\eps^{1/2}\be_{\bu}\|\le Ch^{\theta+\alpha-1}\|\bu\|_\theta$, and
\eqref{eq:uerr} follows from the triangle inequality and
$\|\bu-\bQ_0\bu\|_0\le Ch^\theta\|\bu\|_\theta$, as
$\theta+\alpha-1\le\theta$. \qed
\end{proof}

\begin{remark}\label{rem:compare}
The estimate \eqref{eq:uerr} coincides with the estimate (54) of
\cite{LW2026} for the original scheme at $k=0$, but the proof is
shorter: in the original analysis the identity \eqref{eq:key} contains
an additional boundary term involving the jumps
$e_{\bs,0}-e_{\bs,b}$ of the slack error on element faces, which here
vanishes identically because the simplified scheme carries no slack
component. On the other hand, the numerical solution $\bu_h$ of the
simplified scheme is in general not identical to that of the original
scheme: in the latter the first equation contains the coupling
$(\bpsi_0,\gradw\bs_h)$, which vanishes only at the exact solution
($\bs=0$).
\end{remark}

\begin{remark}\label{rem:rates}
The estimate \eqref{eq:uerr} is consistent with the convergence
behavior observed in Section~\ref{sec:numerical}. For smooth solutions
on domains with an $H^1$-regular Helmholtz decomposition ($\alpha=1$)
it predicts first-order convergence, as confirmed by Examples~1, 4, 5
and~6. For the edge singularity of Example~2
($\bu\in[H^{3/4-\sigma}(\Omega)]^3$ for every $\sigma>0$, on the unit
cube, where $\alpha=1$) it predicts $O(h^{3/4-\sigma})$; the observed
rates increase toward this bound as the mesh refines, reaching
$0.5$--$0.7$ at the finest levels. On the L-shaped domain of
Example~3 ($\bu\in[H^{2/3-\sigma}(\Omega)]^3$, so $\theta=2/3-\sigma$)
the re-entrant corner also limits the regularity of
\eqref{eq:helmholtz} to $\alpha=2/3$, and \eqref{eq:uerr} predicts
$O(h^{1/3-\sigma})$; the observed rates on the hexahedral and
tetrahedral families increase well past this bound, reaching $0.75$
and $0.76$ at the finest levels, while the polyhedral family is
limited by the geometric aliasing of the diagonal cut discussed in
Section~\ref{sec:ex3}. The estimate is likewise respected on the
two-hole domains of Example~7: although the exact solution lies in
$[H^{5/3-\sigma}(\Omega)]^3$, the estimate \eqref{eq:uerr} is
limited to $\theta\le1$, and with $\theta=1$ and $\alpha=2/3$ it
predicts $O(h^{2/3})$; the observed rates $0.83$--$1.35$ lie above
this bound.
\end{remark}

\section{Implementation}\label{sec:implementation}

\subsection{Element matrices}

Let $T$ be a polyhedron with faces $F_1,\dots,F_{n_f}$, outward unit
normals $\bn_i$, and let $\{\be_j\}_{j=1}^3$ be the Cartesian basis.
Denote by $\btau_{1,i},\btau_{2,i}$ the tangential frame on $F_i$ and
by $x_T$ a reference point in $T$ (we use the average of the
vertices). The local ordering of the $3n_f+7$ degrees of freedom is
$(\lambda_0,\lambda_b^1,\dots,\lambda_b^{n_f},q_0^1,q_0^2,q_0^3,
q_b^{1,1},q_b^{1,2},\dots,u^1,u^2,u^3)$. With
\[
A=h_T^{-1}\sum_{i=1}^{n_f}|F_i|,\qquad
B=-h_T^{-1}\big[|F_1|,\dots,|F_{n_f}|\big],\qquad
C=h_T^{-1}\operatorname{diag}\big(|F_i|\big),
\]
and, for $i=1,\dots,n_f$,
\[
D_{i,:}=|F_i|\,(\eps\widehat\bn_i)^{T},\qquad
E=h_T^{-1}\sum_{i=1}^{n_f}|F_i|\,\bc_i\bc_i^{T},\quad
\bc_i\ \text{the matrix of }\widehat\bn_i\times(\cdot),
\]
\[
F_{:,i}=-h_T^{-1}|F_i|\,\bc_i\btau_{1,i},\qquad
F_{:,i+n_f}=-h_T^{-1}|F_i|\,\bc_i\btau_{2,i},
\]
\[
H=\operatorname{diag}\Big(
h_T^{-1}|F_i|\begin{bmatrix}1&0\\0&1\end{bmatrix}\Big)_{i=1}^{n_f},
\qquad
I=\big[-|F_i|\,\btau_{1,i}\ \big|\ -|F_i|\,\btau_{2,i}\big]^{T}\ \text{(row blocks)},
\]
where $\widehat\bn_i$ is the unit normal, the element matrix of the
simplified scheme is
\begin{equation}\label{eq:ke}
K_T=\begin{bmatrix}
A & B & 0 & 0 & 0\\
B^{T} & C & 0 & 0 & D\\
0 & 0 & E & F & 0\\
0 & 0 & F^{T} & H & I\\
0 & D^{T} & 0 & I^{T} & 0
\end{bmatrix},
\qquad
b_T=\begin{bmatrix}
-f(x_T)\,|T|\\
\mathbf 0_{n_f}\\
\bg(x_T)\,|T|\\
\chi(x_{F_i})\,|F_i|\ (\text{on }\Gamma)\\
\mathbf 0_{3}
\end{bmatrix}.
\end{equation}
The volume $|T|$ is computed by the divergence theorem,
$|T|=\frac13\sum_{F\subset\partial T}(x_F-x_T)\cdot\bn_F\,|F|$ with
outward normals, which is exact for any planar-faced polyhedron; face
areas of non-triangular faces are obtained by fan triangulation from
the first vertex, which requires the vertices of each face to be
stored in their cyclic order. The blocks $E$, $F$ and $I$ involve only
the face normals and the tangential frames and are independent of the
face shape beyond its area, which makes the implementation identical
for tetrahedra, hexahedra and general polyhedra.

We note that the tangential frame on a face shared by two elements must be
assembled with a consistent orientation. We compute the frame from a
fixed unit vector $\bn_{\rm global}$ per face (e.g. the normal of the
element with the smaller index) and attach a sign
$\sigma=\operatorname{sign}(\widehat\bn_{\rm out}\cdot\bn_{\rm global})$
to the frame of each adjacent element. This guarantees that the
off-diagonal blocks $F$ and $I$ assembled from the two sides of an
interior face have opposite signs, so that $\bq_b$ is single-valued.

\subsection{Mesh families}

Three families of meshes are used in the experiments:

\begin{itemize}
\item[(i)] \emph{Hexahedral meshes} obtained by a uniform Cartesian
partition of a bounding box into cubes of size $h$; elements outside
the domain are removed (for the L-shaped and cavity domains the
removal criterion uses element centers, which yields a
staircase/hexagonal approximation of the boundary on the coarsest
levels).
\item[(ii)] \emph{Tetrahedral meshes} obtained by splitting each cube
into six tetrahedra along a fixed diagonal (the standard ``TET6''
pattern), followed by the same removal procedure.
\item[(iii)] \emph{Polyhedral meshes} obtained by a uniform
two-dimensional hexagonal (``honeycomb'') partition of the
cross-section, extruded in the third direction with layers spaced
$h/2$ apart; each element is a hexagonal prism spanning two layers,
so that its quadrilateral side faces carry an additional ring of
vertices at mid-height ($18$ nodes, $8$ faces: two hexagons and six
quadrilaterals).
\end{itemize}

All three families are conforming and shape-regular, and the scheme
\eqref{eq:scheme1}--\eqref{eq:scheme2} applies verbatim. On hexahedral
and tetrahedral meshes the face normals are computed from the
difference of neighboring vertices (the ``edge'' convention), while on
the polyhedral mesh the hexagonal faces use the face-center convention;
both yield the correct outward orientation through the divergence
theorem. The characteristic mesh size used in the error measure is
$h=N_T^{-1/3}$ on hexahedral meshes, $\sqrt3\,h$ on tetrahedral meshes
(matching the diameter of the tetrahedra), and $h$ on polyhedral
meshes.

\subsection{Boundary conditions}

Boundary faces are identified as faces belonging to exactly one
element. On the outer boundary $\Gamma_0$ the Dirichlet conditions
$\lambda_b=0$ and the tangential boundary condition
$\bu\times\bn=\chi$ are imposed: the former by elimination of the
corresponding rows and columns, the latter through the load term
$\langle\chi,\bpsi_b\rangle_\Gamma$ in \eqref{eq:Gform}. The data
$\chi$ is sampled at face centers, $\chi(x_F)=\bu_{\rm
exact}(x_F)\times\bn_{\rm out}$, where $\bn_{\rm out}$ is the
\emph{outward} normal; sampling at edge midpoints instead of face
centers was found to corrupt the approximation of
$\langle\chi,\bpsi_b\rangle_\Gamma$ on quadrilateral and hexagonal
faces and is not used. On each internal boundary component
$\Gamma_i$ the per-face traces $\lambda_b|_F$ are tied to a single
global constant through the augmented system \eqref{eq:augmented}, the
algebraic realization of the discrete flux condition
\eqref{eq:fluxdisc}.

\section{Numerical experiments}\label{sec:numerical}

We report seven numerical experiments. Example~1 has a smooth solution
and anisotropic coefficient $\eps=\operatorname{diag}(3,2,1)$ on the
unit cube; Example~2 has an edge singularity of regularity
$H^{3/4-\sigma}$; Example~3 is posed on an L-shaped domain with a
re-entrant corner of regularity $H^{2/3-\sigma}$; Example~4 concerns a
cube with a cubic cavity, i.e. $J=1$ internal boundary component with
flux constant $\alpha_1=-4\pi$; Example~5 is a circulation problem on
a domain with a through-hole. Examples~6 and~7 are posed on the
two-through-hole configurations of \cite{LW2026}: Example~6 uses the
domain $\Omega_C$ with two identical square holes and a smooth
solution, while Example~7 combines two holes of \emph{different}
shape---one square and one L-shaped---with a corner-singular solution
of regularity $H^{5/3-\sigma}$. Examples 2--7 are the low-regularity and
nontrivial-topology tests adapted from \cite{CDTW2022,LW2026} to the
tangential boundary condition setting.

All errors are measured in the mesh-dependent norm
\begin{equation}\label{eq:errnorm}
\|e_{\bu}\|_h:=\Big(\sum_{T\in\bT}|T|\,
\big|\bu(x_T)-\bu_h|_T\big|^2\Big)^{1/2},
\end{equation}
where $x_T$ is the element center and $|T|$ the element volume,
i.e.\ the midpoint quadrature of the $L^2$ norm of the piecewise
constant error; for the piecewise constant approximation
$\bu_h$ used here this is the natural discrete $L^2$ measure (the
exact $L^2$ norm would require quadrature of a singular integrand on
the curved or staircased elements of the irregular domains). The
reported convergence rate between two consecutive levels is
$r=\log(\|e_{\bu}\|_{h_1}/\|e_{\bu}\|_{h_2})/\log(h_1/h_2)$. All
systems are solved by the dense pseudoinverse ($N\le3\times10^3$) or
LSMR with tolerance $10^{-12}$.

\subsection{Storage and solver statistics}\label{sec:solverstat}

Before turning to the individual examples we quantify the reduction in
storage and document the behavior of the linear solvers on the
singular systems; since these properties depend only on the mesh, we
report them for the discretizations used below.

\paragraph{Storage}
For a mesh of $N_T$ elements with $n_f$ faces per element and $N_F$
faces in total, counting the structurally nonzero entries of the
assembled symmetric stiffness matrix (both triangular parts are
stored) gives
\begin{equation}\label{eq:nnz}
\operatorname{nnz}_{\rm simple}=10N_T+5N_F+32\,n_fN_T,\qquad
\operatorname{nnz}_{\rm full}=12N_T+7N_F+40\,n_fN_T,
\end{equation}
where the second count refers to the original scheme of \cite{LW2026}:
its two additional unknowns $\bs=\{s_0,s_b\}$ contribute the
stabilizer blocks of $s_2$ together with the coupling term
$(\bpsi_0,\gradw s)$. Table~\ref{tab:storage} reports the dimension
and the nonzero counts on the finest mesh of each family used in
Example~1 below. The saving is about $20\%$ both in dimension and in
storage, uniformly over the three mesh families.

\begin{table}[htbp]
\centering
\caption{Degrees of freedom and structural nonzero counts of the
assembled stiffness matrix on the finest mesh of each family in
Example~1 ($h=1/8$); $n_f=6,4,8$ for the hexahedral, tetrahedral and
polyhedral family, respectively. ``Full'' refers to the original
scheme of \cite{LW2026}.}
\label{tab:storage}
\begin{tabular}{lrrrrrrr}
\toprule
& & & \multicolumn{2}{c}{$N_{\rm dof}$} &
\multicolumn{2}{c}{nnz} & \\
\cmidrule(lr){4-5}\cmidrule(lr){6-7}
mesh & $N_T$ & $N_F$ & simple & full & simple & full & saving\\
\midrule
hexahedral  & 512  & 1728 & 8,768  & 11,008 & 112,064 & 141,120 & 20.6\%\\
tetrahedral & 3072 & 6528 & 41,088 & 50,688 & 456,576 & 574,080 & 20.5\%\\
polyhedral  & 680  & 3093 & 14,039 & 17,812 & 196,345 & 247,411 & 20.6\%\\
\bottomrule
\end{tabular}
\end{table}

\paragraph{Singular solves}
By Lemma~\ref{lem:kernel} the stiffness matrix is singular with a
kernel confined to the $(\lambda,\bq)$ block. Numerically, on the
hexahedral meshes of Example~1 with $h=1/2$ and $h=1/4$ the matrix
(pinned on the boundary $\lambda_b$ degrees of freedom only,
cf.~Remark~\ref{rem:pinning}) has nullity $6$ and $12$, respectively,
and on the two-hole geometry of Example~7 with $h=1/2$ the nullity is
$50$; in every case the numerically computed null vectors have a
$\bu$-component of order $10^{-14}$ or smaller, in agreement with
Lemma~\ref{lem:kernel}.
Table~\ref{tab:solver} collects the solver statistics on hexahedral
meshes. For Example~1 with $h=1/4$, the $\bu$-components returned by
the dense pseudoinverse and by LSMR agree to $8.1\times10^{-10}$ in
relative norm. For Example~7 the relative residual of the
pseudoinverse solve stagnates at $1.2\times10^{-5}$; the residual,
however, lies entirely in the numerical kernel
($\|P_{\ker}r\|/\|r\|=1$ to machine precision) and its $\bu$-component
is of order $10^{-13}$. The inconsistency stems from the face-center
quadrature of the boundary data $\chi$, which satisfies the discrete
compatibility condition of the kernel modes only to second order in
$h$; by Lemma~\ref{lem:kernel} it cannot pollute $\bu$.
The stopping tests of LSMR distinguish the two residuals: the
stationarity test monitors the normal-equation residual
$\|K^{T}(b-KX)\|$, while the residual test monitors
$\|b-KX\|$; the ``relres'' columns of the tables report the latter,
which can stagnate above the tolerance on the slightly inconsistent
systems even when the stationarity condition is already met.
Across the 59 LSMR solves of Section~\ref{sec:numerical}, $48$
terminate on the least-squares stationarity condition and $9$ on the
residual condition; the two exceptions are the finest polyhedral mesh
of Example~6, which reaches the iteration limit $\max(2\times10^{4},
5N)$ at a relative residual of $9.1\times10^{-6}$, and the finest
hexahedral mesh of Example~7 ($1.1\times10^{6}$ unknowns), whose solve
was stopped after $2.8\times10^{6}$ iterations at a relative residual
of $3.8\times10^{-6}$, with the relative update per $2500$ iterations
already down to $2.3\times10^{-7}$.
The largest solve of the paper is the finest tetrahedral mesh of
Example~5 ($1.5\times10^{7}$ unknowns, $1.7\times10^{8}$ nonzeros),
run with a GPU-accelerated segmented LSMR on a single Tesla V100: it
terminates after $6.0\times10^{4}$ iterations at a relative residual
of $1.8\times10^{-5}$, with the relative update of $\bu$ below
$10^{-6}$ and the error stagnating over the final $4\times10^{4}$
iterations. Raising the limit
to $6\times10^{5}$ iterations terminates on the stationarity
condition after $4.9\times10^{5}$ iterations, and the $\bu$-component
changes by only $1.5\times10^{-3}$ in relative norm between
$3\times10^{5}$ iterations and convergence---two orders of magnitude
below the discretization error. Likewise, for Example~3 on polyhedral
meshes, whose relative residual stagnates at $1.2\times10^{-2}$
because of the geometric aliasing discussed in Section~\ref{sec:ex3},
tightening the tolerance to $10^{-13}$ and quadrupling the iteration
limit changes the $\bu$-component by $8.4\times10^{-10}$ in relative
norm.

\begin{table}[htbp]
\centering
\caption{Solver statistics on hexahedral meshes. $N$ is the assembled
dimension, ``itn'' the LSMR iteration count on the pinned system, and
``relres'' the relative residual $\|b-KX\|/\|b\|$.}
\label{tab:solver}
\begin{tabular}{ccclrr}
\toprule
example & $h$ & $N$ & solver & itn & relres\\
\midrule
1 & $1/4$  & 1,168   & pinv/LSMR & 612    & $3.2\times10^{-10}$\\
1 & $1/8$  & 8,768   & LSMR      & 2,399  & $2.4\times10^{-9}$\\
1 & $1/16$ & 67,840  & LSMR      & 9,032  & $1.5\times10^{-8}$\\
7 & $1/2$  & 2,668   & pinv      & --     & $1.2\times10^{-5}$\\
7 & $1/4$  & 19,376  & LSMR      & 9,715  & $4.4\times10^{-7}$\\
7 & $1/8$  & 147,136 & LSMR      & 68,941 & $7.7\times10^{-8}$\\
\bottomrule
\end{tabular}
\end{table}

\subsection{Example 1: smooth solution with anisotropic coefficient}
\label{sec:ex1}

\begin{figure}[htbp]\centering
\includegraphics[width=\textwidth]{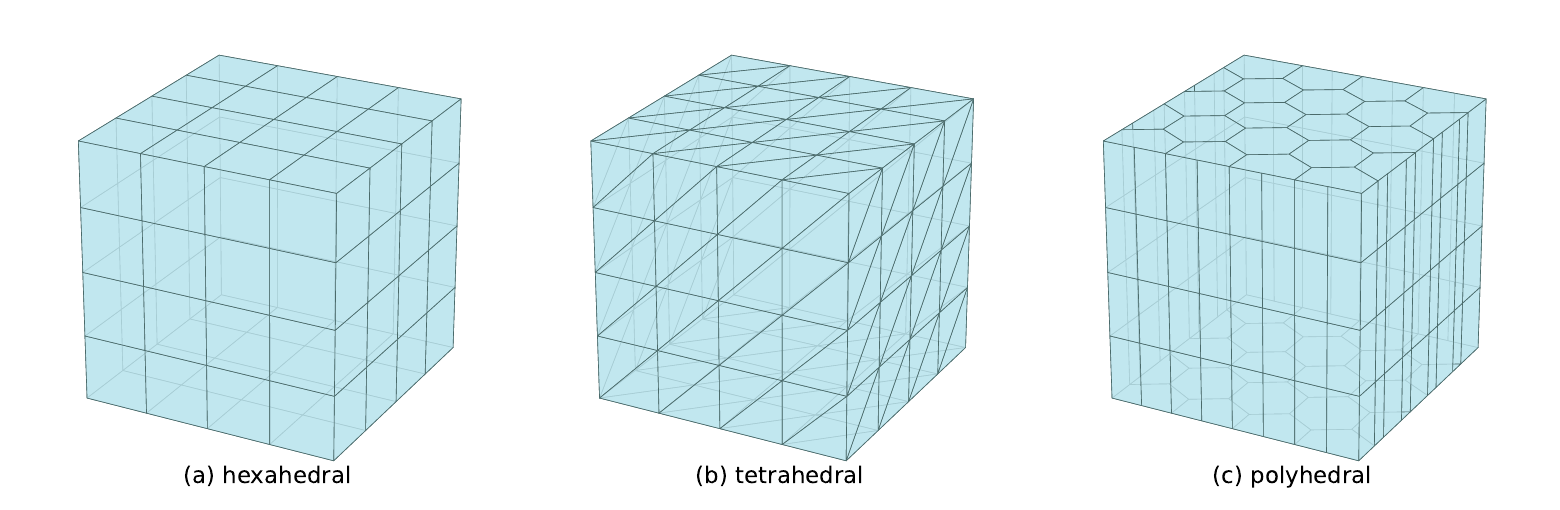}
\caption{Example 1. The three mesh families on the unit cube
($h=1/4$): hexahedral (left), tetrahedral (middle) and polyhedral
hexagonal-prism (right).}
\label{fig:meshcube}
\end{figure}

\begin{figure}[htbp]\centering
\includegraphics[width=\textwidth]{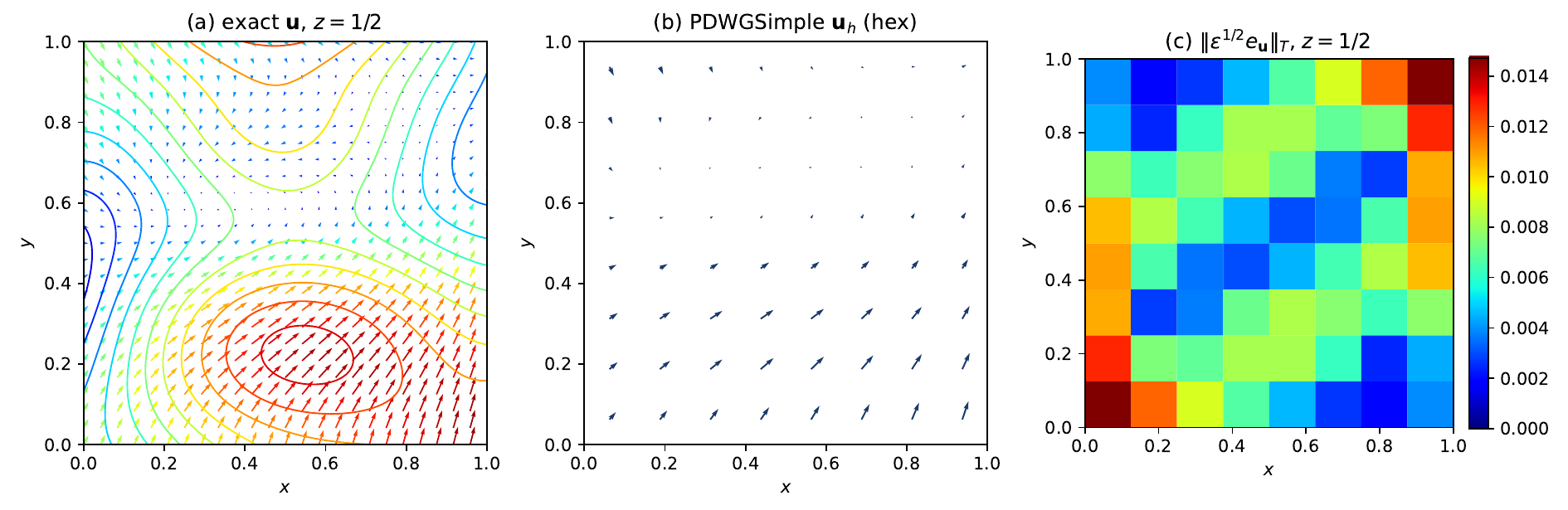}
\caption{Example 1 on the $z=0.5$ plane at $h=1/8$ (hexahedral mesh):
(a) exact solution $\bu$ with $|\bu|$ contours; (b) computed solution
$\bu_h$; (c) elementwise error distribution on the cutting planes.}
\label{fig:ex1}
\end{figure}

Let $\Omega=(0,1)^3$, $\eps=\operatorname{diag}(3,2,1)$ and
\[
\bu=\begin{bmatrix}
\sin(\pi x)\sin(2\pi y)+z\\
\cos(\pi y)\sin(\pi z)+x\\
\sin(\pi z)\sin(\pi x)+y
\end{bmatrix},
\]
with $\chi=\bu\times\bn$ on $\Gamma$; the data $f$, $\bg$ are
computed from \eqref{eq:dc}. Figure~\ref{fig:meshcube} shows the three
mesh families on the unit cube, and Figure~\ref{fig:ex1} compares the
exact and computed solutions together with the elementwise error
distribution on cutting planes.

Table~\ref{tab:ex1} reports the errors and convergence rates on the
three mesh families, together with the number of degrees of freedom.
First-order convergence is observed on all three families (the
coarsest polyhedral level is still pre-asymptotic), in agreement with
the theory of \cite{LW2026} for smooth solutions.

\begin{table}[htbp]\centering
\caption{Example 1. Errors $\|e_{\bu}\|_h$, convergence rates and
degrees of freedom of the simplified scheme on hexahedral, tetrahedral
and polyhedral meshes.}
\label{tab:ex1}
\small
\begin{tabular}{c|cc|cc|cc}
\toprule
& \multicolumn{2}{c|}{Hexahedral} & \multicolumn{2}{c|}{Tetrahedral}
& \multicolumn{2}{c}{Polyhedral}\\
$1/h$ & $\|e_{\bu}\|_h$ & Rate & $\|e_{\bu}\|_h$ & Rate
& $\|e_{\bu}\|_h$ & Rate\\
\midrule
2 & 4.6193e-01 &  & 2.6054e-01 &  & 2.9595e-01 & \\
4 & 2.0164e-01 & 1.20 & 1.1944e-01 & 1.13 & 2.4737e-01 & 0.26\\
8 & 1.0549e-01 & 0.93 & 5.4282e-02 & 1.14 & 1.1962e-01 & 1.05\\
16 & 4.0872e-02 & 1.37 & 2.6302e-02 & 1.05 & 4.6072e-02 & 1.38\\
\bottomrule
\end{tabular}
\end{table}

\begin{table}[htbp]\centering
\caption{Example 1. Comparison of the simplified scheme (Simple) and
the original scheme of \cite{LW2026} (Full) at $h=1/8$: error, degrees
of freedom and relative saving.}
\label{tab:ex1full}
\small
\begin{tabular}{c|c|c|c|c}
\toprule
Mesh & Scheme & $\|e_{\bu}\|_h$ & $N_{\rm dof}$ & saving\\
\midrule
Hexahedral  & Simple & 1.0549e-01 & 8768  & \multirow{2}{*}{20.3\%}\\
            & Full   & 1.0599e-01 & 11008 & \\
\midrule
Tetrahedral & Simple & 5.4282e-02 & 41088 & \multirow{2}{*}{18.9\%}\\
            & Full   & 5.5527e-02 & 50688 & \\
\midrule
Polyhedral  & Simple & 1.1962e-01 & 14039 & \multirow{2}{*}{21.2\%}\\
            & Full   & 1.2080e-01 & 17812 & \\
\bottomrule
\end{tabular}
\end{table}

Table~\ref{tab:ex1full} compares the simplified scheme with the
original scheme of \cite{LW2026} at $h=1/8$. Both columns are fresh
simulations run on the same meshes with no parameter retuning (the
stabilization parameters are $\rho_i=1$ in both schemes) and are
postprocessed with the same volume-weighted norm \eqref{eq:errnorm}.
The Full system was assembled exactly from the element formulas of
\cite{LW2026}; the mean constraint $(s_0,1)=0$ of the multiplier
space is enforced by one additional Lagrange multiplier row. The
errors of the two schemes agree to within $0.5\%$--$2.3\%$ (the small
difference stems from the minimum-norm solution of the singular
simplified system), while the
simplified scheme uses $19\%$--$21\%$ fewer degrees of freedom on all
three mesh families.

\subsection{Example 2: edge singularity}\label{sec:ex2}

Let $\Omega=(0,1)^3$, $\eps=I$, and
\[
\bu=\nabla\big(r^{3/4}\cos(3\theta/4)\big),
\]
where $(r,\theta)$ are the polar coordinates in the $xy$-plane
centered at the origin. This is the gradient of a harmonic function
that is singular along the edge $\{x=y=0\}$; $\bu$ behaves like $r^{-1/4}$ there and belongs to
$H^{3/4-\sigma}(\Omega)^3$ for every $\sigma>0$. The data are
$f=\dvv\bu=0$, $\bg=\curl\bu=\mathbf0$, and
$\chi=\bu\times\bn$ on $\Gamma$.

\begin{figure}[htbp]\centering
\includegraphics[width=\textwidth]{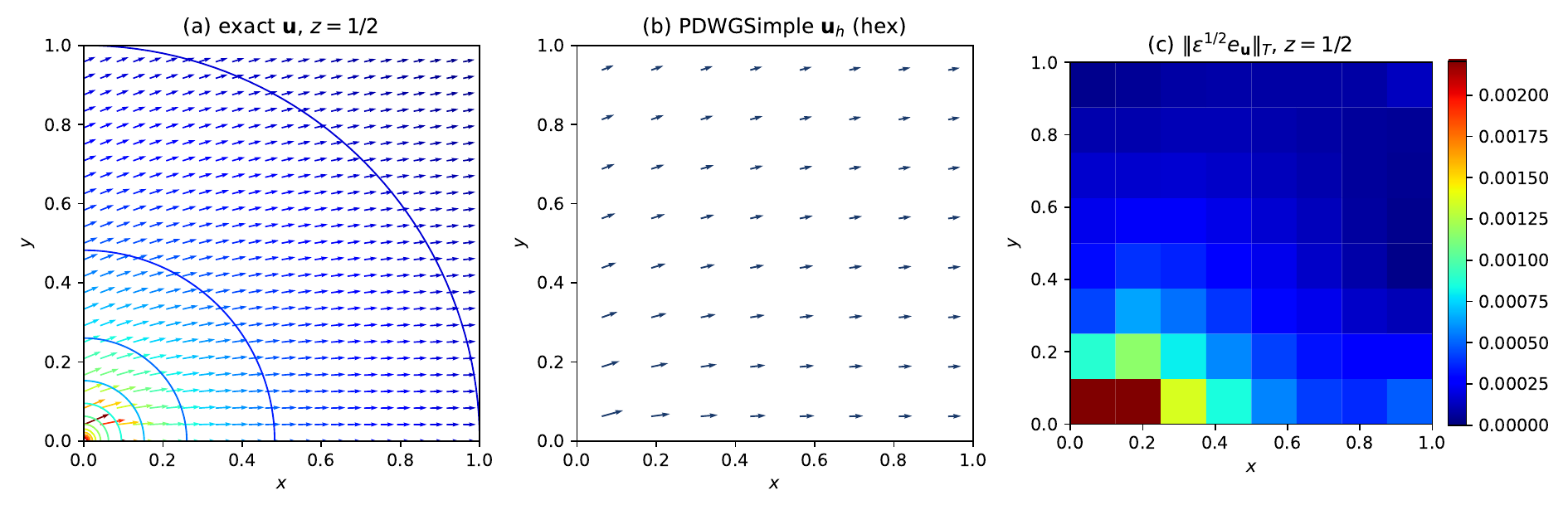}
\caption{Example 2 at $h=1/8$ (hexahedral mesh): (a) exact solution on
the $z=0.5$ plane with $|\bu|$ contours; (b) computed solution; (c)
elementwise error distribution.}
\label{fig:ex2}
\end{figure}

\begin{table}[htbp]\centering
\caption{Example 2. Errors and convergence rates on the three mesh
families. The regularity $H^{3/4-\sigma}$ limits the rate to
$O(h^{3/4-\sigma})$; the observed rates increase toward this bound as
the mesh is refined.}
\label{tab:ex2}
\small
\begin{tabular}{c|cc|cc|cc}
\toprule
& \multicolumn{2}{c|}{Hexahedral} & \multicolumn{2}{c|}{Tetrahedral}
& \multicolumn{2}{c}{Polyhedral}\\
$1/h$ & $\|e_{\bu}\|_h$ & Rate & $\|e_{\bu}\|_h$ & Rate
& $\|e_{\bu}\|_h$ & Rate\\
\midrule
2 & 2.8631e-02 &  & 2.4762e-02 &  & 3.7128e-02 & \\
4 & 2.3607e-02 & 0.28 & 1.8454e-02 & 0.42 & 2.4561e-02 & 0.60\\
8 & 1.7182e-02 & 0.46 & 1.3253e-02 & 0.48 & 1.8581e-02 & 0.40\\
16 & 1.1881e-02 & 0.53 & 9.1587e-03 & 0.53 & 1.1296e-02 & 0.72\\
\bottomrule
\end{tabular}
\end{table}

Figure~\ref{fig:ex2} and Table~\ref{tab:ex2} show that the simplified
scheme handles the edge singularity on all three mesh families: the
error is concentrated near the singular edge $\{x=y=0\}$, and the
convergence rate increases steadily with refinement, reaching
$0.53$, $0.53$ and $0.72$ at the finest hexahedral, tetrahedral and
polyhedral levels, respectively. The rates remain below the
theoretical bound $O(h^{3/4-\sigma})$ but are consistent with the
regularity-limited convergence trend as the mesh resolves the
singularity localized along a one-dimensional set.

\subsection{Example 3: L-shaped domain}\label{sec:ex3}

\begin{figure}[htbp]\centering
\includegraphics[width=\textwidth]{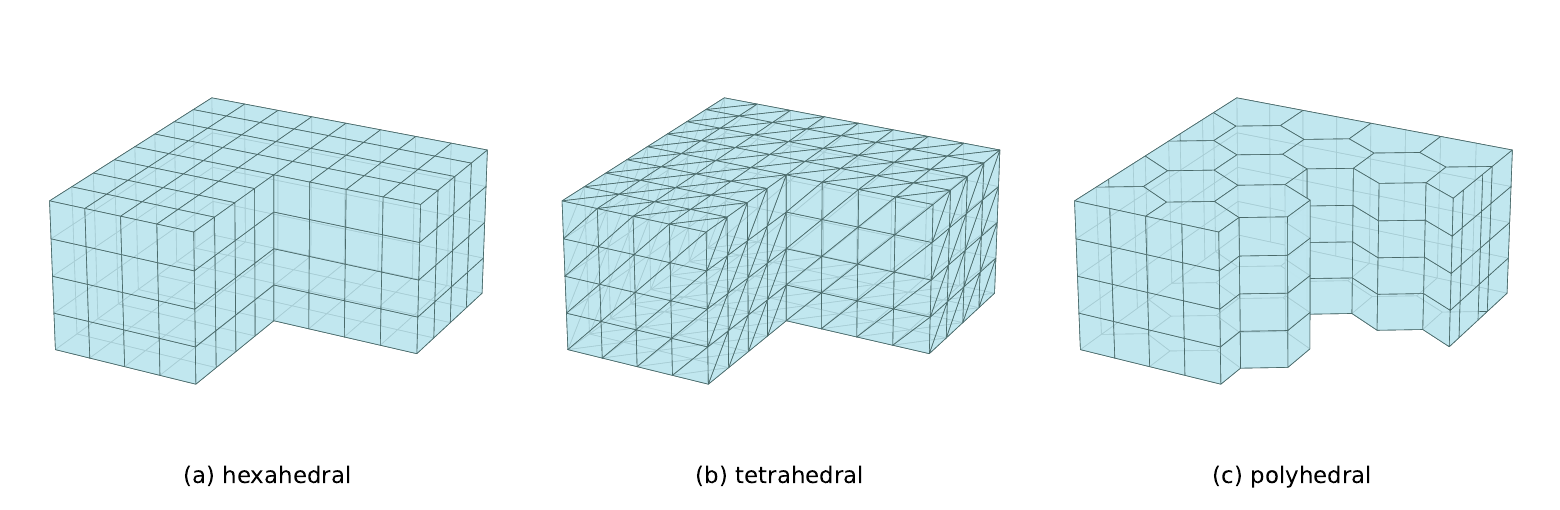}
\caption{Example 3. The three mesh families on the L-shaped domain
($h=1/4$): hexahedral (left), tetrahedral (middle) and polyhedral
(right).}
\label{fig:meshl}
\end{figure}

Let $\Omega=(-1,1)^2\setminus[0,1]\times[-1,0]$ be the extruded L-shaped domain, with $\eps=I$ and
\[
\bu=\nabla\big(r^{2/3}\sin(2\theta/3)\big)
+\nabla\big(x^2+y^2+z^2\big),
\]
where $(r,\theta)$ are the polar coordinates in the $xy$-plane
centered at the origin, with $\theta\in[0,2\pi)$.
The first term is the gradient of the singular harmonic
eigenfunction of the L-shaped cross-section (vanishing trace on the
two re-entrant faces) and the second is a smooth global gradient
field. The data are $f=\dvv\bu=6$, $\bg=\curl\bu=\mathbf0$, and
$\chi=\bu\times\bn$ on $\Gamma$. Since $\bu$ behaves like $r^{-1/3}$
at the re-entrant corner, $\bu\in H^{2/3-\sigma}(\Omega)^3$ for every
$\sigma>0$ (the singular potential lies in $H^{5/3-\sigma}$). The domain
is discretized by removing elements from a bounding-box partition;
Figure~\ref{fig:meshl} shows the three mesh families on the L-shaped
domain.

\begin{figure}[htbp]\centering
\includegraphics[width=\textwidth]{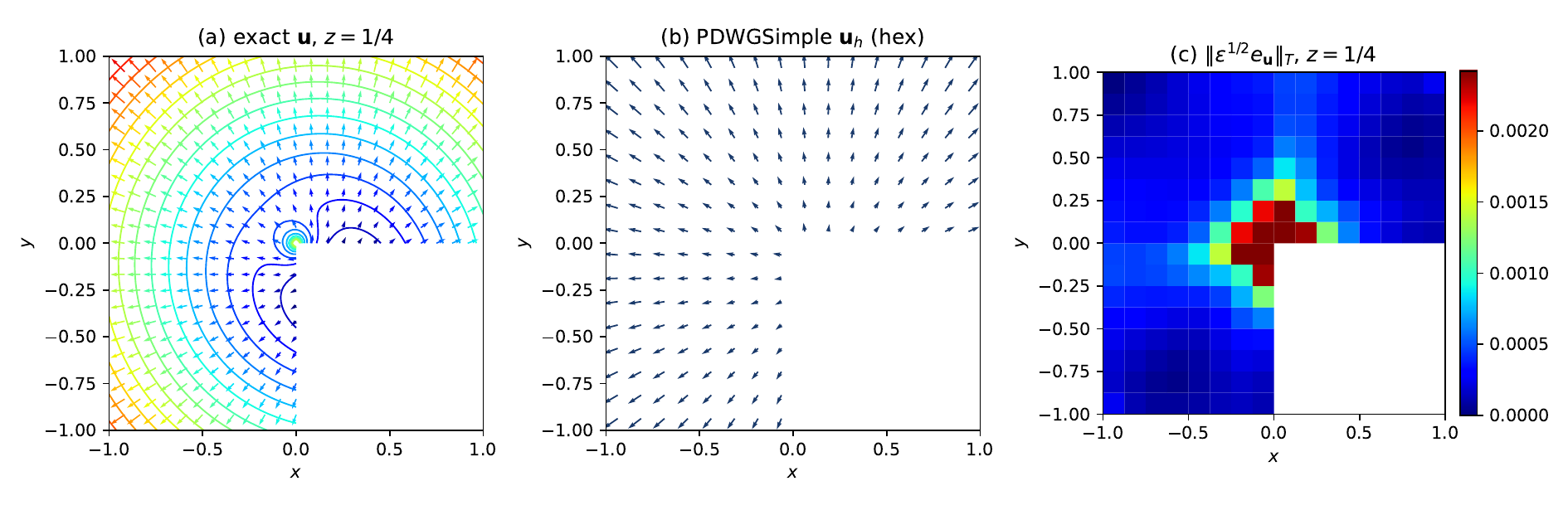}
\caption{Example 3 at $h=1/8$ (hexahedral mesh): (a) exact solution on
the $z=0.25$ plane with $|\bu|$ contours; (b) computed solution; (c)
elementwise error distribution.}
\label{fig:ex3}
\end{figure}

\begin{table}[htbp]\centering
\caption{Example 3. Errors and convergence rates on the three mesh
families.}
\label{tab:ex3}
\small
\begin{tabular}{c|cc|cc|cc}
\toprule
& \multicolumn{2}{c|}{Hexahedral} & \multicolumn{2}{c|}{Tetrahedral}
& \multicolumn{2}{c}{Polyhedral}\\
$1/h$ & $\|e_{\bu}\|_h$ & Rate & $\|e_{\bu}\|_h$ & Rate
& $\|e_{\bu}\|_h$ & Rate\\
\midrule
2 & 5.8737e-02 &  & 7.7763e-02 &  & 3.1749e+00 & \\
4 & 5.1395e-02 & 0.19 & 4.7447e-02 & 0.71 & 8.4686e-02 & 5.23\\
8 & 3.3775e-02 & 0.61 & 2.7929e-02 & 0.76 & 3.0009e-01 & $-1.83$\\
16 & 2.0097e-02 & 0.75 & 1.6524e-02 & 0.76 & 2.4505e-01 & 0.29\\
\bottomrule
\end{tabular}
\end{table}

On the hexahedral and tetrahedral meshes the rates increase well past
the theoretical bound $O(h^{1/3-\sigma})$ of Remark~\ref{rem:rates}
as the mesh resolves the corner, reaching $0.75$ and $0.76$ at the
finest available levels.
On the polyhedral mesh the extruded hexagonal partition approximates
the diagonal cut $\{x=-y\}$ of the re-entrant corner by a staircase;
the resulting geometric aliasing dominates the discretization error
and makes the error sequence non-monotone, with a rate of $0.29$
between the two finest levels. The coarsest level ($h=1/2$, only $10$
elements) is far pre-asymptotic and the $h=1/4$ level is accidentally
accurate, so the apparent rates $5.23$ and $-1.83$ between the first
three levels carry no asymptotic meaning. The
computed solution on the cutting plane (Figure~\ref{fig:ex3}) is
visually indistinguishable from the exact one away from the corner.

\subsection{Example 4: cavity with internal boundary}\label{sec:ex4}

Let $\Omega=(-2,2)^3\setminus[-1,1]^3$ be the cube of side $4$ with a
centered cubic cavity of side $2$, with $\eps=I$ and $J=1$ internal
boundary component $\Gamma_1=\partial[-1,1]^3$. The exact solution is
\[
\bu=\begin{pmatrix}x^2y\\ y^2z\\ z^2x\end{pmatrix}
-\nabla\Big(\frac{1}{R}\Big),\qquad R=\sqrt{x^2+y^2+z^2},
\]
a smooth polynomial field plus the point-source gradient centered
inside the cavity, so that $-\nabla(1/R)$ is harmonic in $\Omega$.
The data are
\[
f=\dvv\bu=2(xy+yz+zx),\quad
\bg=\curl\bu=-(y^2,z^2,x^2)^{\mathsf T},\quad
\chi=\bu\times\bn\ \text{on }\Gamma=\Gamma_0\cup\Gamma_1.
\]
The polynomial part contributes no net flux through $\Gamma_1$ (its
divergence integrates to zero over the cube by symmetry), hence the
flux constraint is
$\langle\eps\bu\cdot\bn_1,1\rangle_{\Gamma_1}=\alpha_1=-4\pi$,
carried entirely by the point-source part.

\begin{figure}[htbp]\centering
\includegraphics[width=\textwidth]{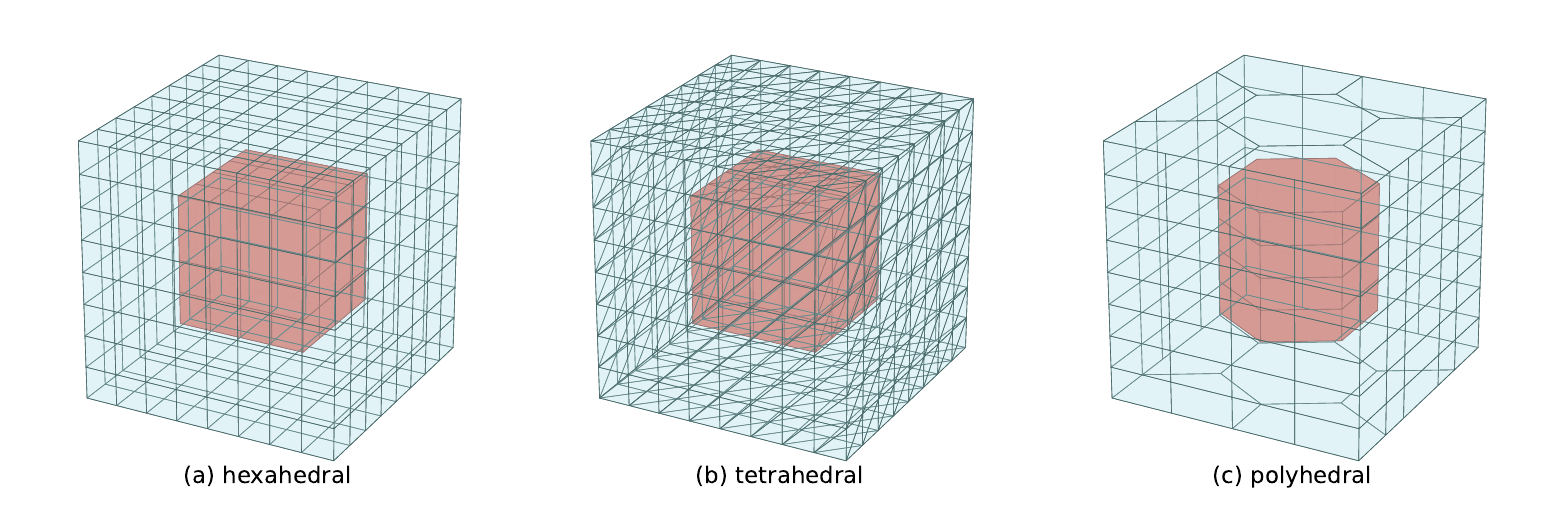}
\caption{Example 4. The three mesh families on the cavity domain
($h=1/2$); the internal boundary $\Gamma_1$ is highlighted in red.}
\label{fig:meshcavity}
\end{figure}

\begin{figure}[htbp]\centering
\includegraphics[width=\textwidth]{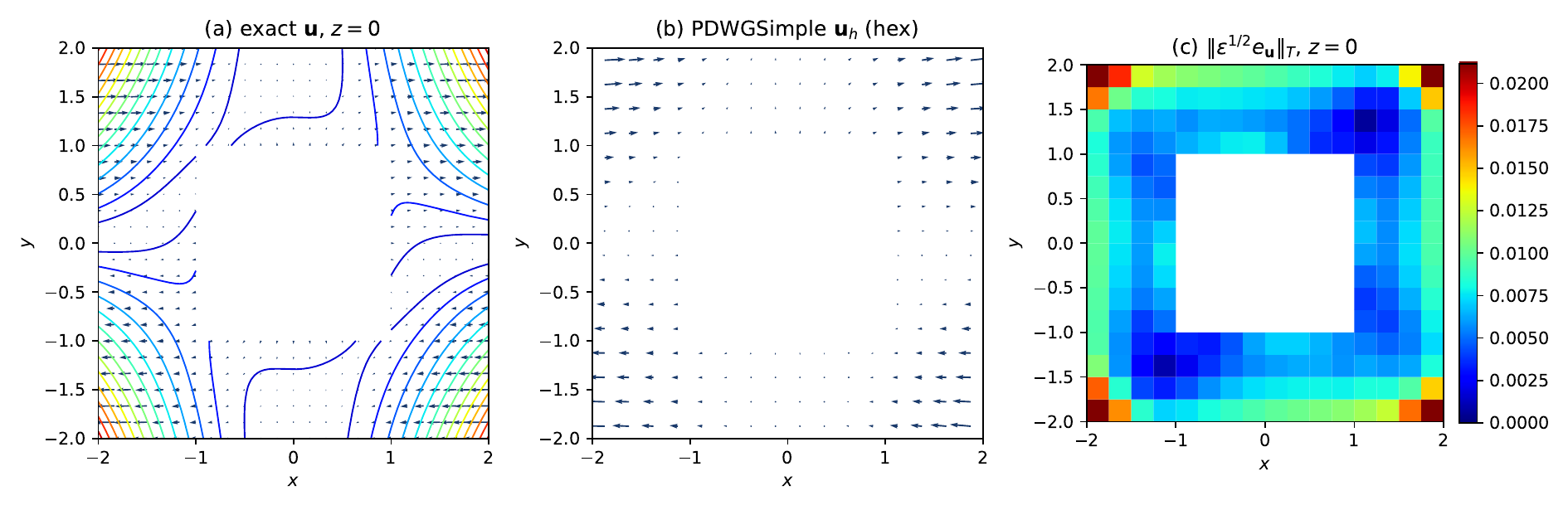}
\caption{Example 4 at $h=1/4$ (hexahedral mesh): (a) exact solution on
the $z=0$ plane with $|\bu|$ contours; (b) computed solution; (c)
elementwise error distribution. The white square is the cavity
cross-section.}
\label{fig:ex4}
\end{figure}

\begin{table}[htbp]\centering
\caption{Example 4. Errors and convergence rates on the three mesh
families.}
\label{tab:ex4}
\small
\begin{tabular}{c|cc|cc|cc}
\toprule
& \multicolumn{2}{c|}{Hexahedral} & \multicolumn{2}{c|}{Tetrahedral}
& \multicolumn{2}{c}{Polyhedral}\\
$1/h$ & $\|e_{\bu}\|_h$ & Rate & $\|e_{\bu}\|_h$ & Rate
& $\|e_{\bu}\|_h$ & Rate\\
\midrule
2 & 1.8576e+00 &  & 9.9981e-01 &  & 4.4733e+00 & \\
4 & 7.1855e-01 & 1.37 & 3.6776e-01 & 1.44 & 2.6618e+00 & 0.75\\
8 & 2.3559e-01 & 1.61 & 1.5925e-01 & 1.21 & 1.1783e+00 & 1.18\\
\bottomrule
\end{tabular}
\end{table}

The flux constraint is enforced through the augmented system
\eqref{eq:augmented} with one shared trace constant $\mu_1$ on
$\Gamma_1$. The total area of $\Gamma_1$ equals $24$ exactly (six
faces of area $4$ each) on all three families, so the discrete flux
condition \eqref{eq:fluxdisc} is well defined at every level.
Table~\ref{tab:ex4} shows rates $1.37$ and $1.61$ on the
hexahedral family and $1.44$ and $1.21$ on the tetrahedral family; on
the polyhedral family the coarse level ($h=1/2$, $52$ elements) is
pre-asymptotic (rate $0.75$), and the rate recovers to $1.18$ at the
finest level. The elementwise error in Figure~\ref{fig:ex4}(c) concentrates near $\Gamma_1$, where
the solution has its largest gradient. The observed convergence rates exceed the theoretical rate established in Section~\ref{sec:error}, suggesting a possible superconvergence effect for the simplified numerical scheme.

\subsection{Example 5: circulation on a through-hole domain}
\label{sec:ex5}

Let $\Omega=(-2,2)^3\setminus\big([-1,1]\times[-1,1]\times(-2,2)\big)$
be a cube with a square through-hole in the $z$-direction. The domain
is doubly connected (first Betti number one), but its boundary is
connected, so the harmonic field space
$\{\bv:\dvv\bv=0,\, \curl\bv=0,\ \bv\times\bn=0\text{ on }\Gamma\}$ is
trivial and the tangential data alone select a unique solution; no
multiplier constraint is needed in this example. We take $\eps=I$ and
the circulating field
\[
\bu=-w(z)\,\nabla\theta
=\frac{w(z)}{x^2+y^2}\begin{pmatrix}y\\-x\\0\end{pmatrix},\quad
w(z)=1+\sin(\pi z/4),
\]
where $\theta$ is the polar angle in the $xy$-plane. Although
$\theta$ is multivalued, its gradient is a well-defined
field circulating around the hole, modulated in $z$ by $w$. The data
are
\[
f=\dvv\bu=0,\quad
\bg=\curl\bu=\frac{w'(z)}{x^2+y^2}\begin{pmatrix}x\\y\\0\end{pmatrix}
,\quad
\chi=\bu\times\bn\ \text{on }\Gamma,
\]
where $w'(z)=\tfrac{\pi}{4}\cos(\pi z/4).$

\begin{figure}[htbp]\centering
\includegraphics[width=\textwidth]{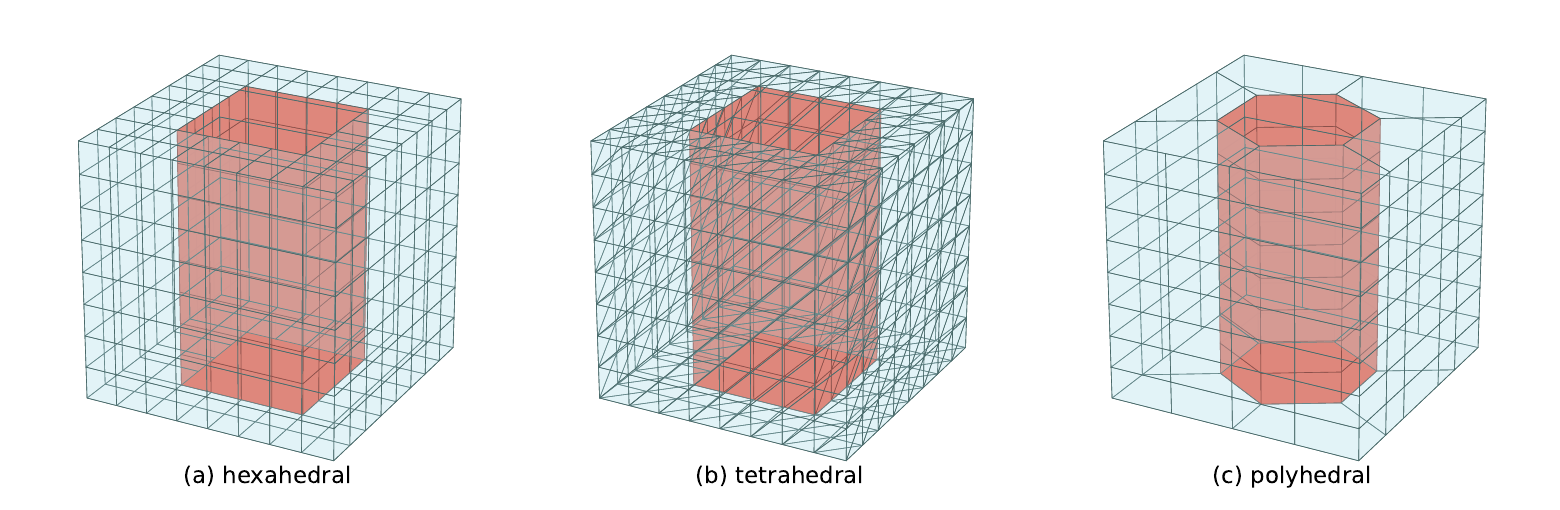}
\caption{Example 5. The three mesh families on the through-hole domain
($h=1/2$); the hole boundary is highlighted in red.}
\label{fig:meshtorus}
\end{figure}

\begin{figure}[htbp]\centering
\includegraphics[width=\textwidth]{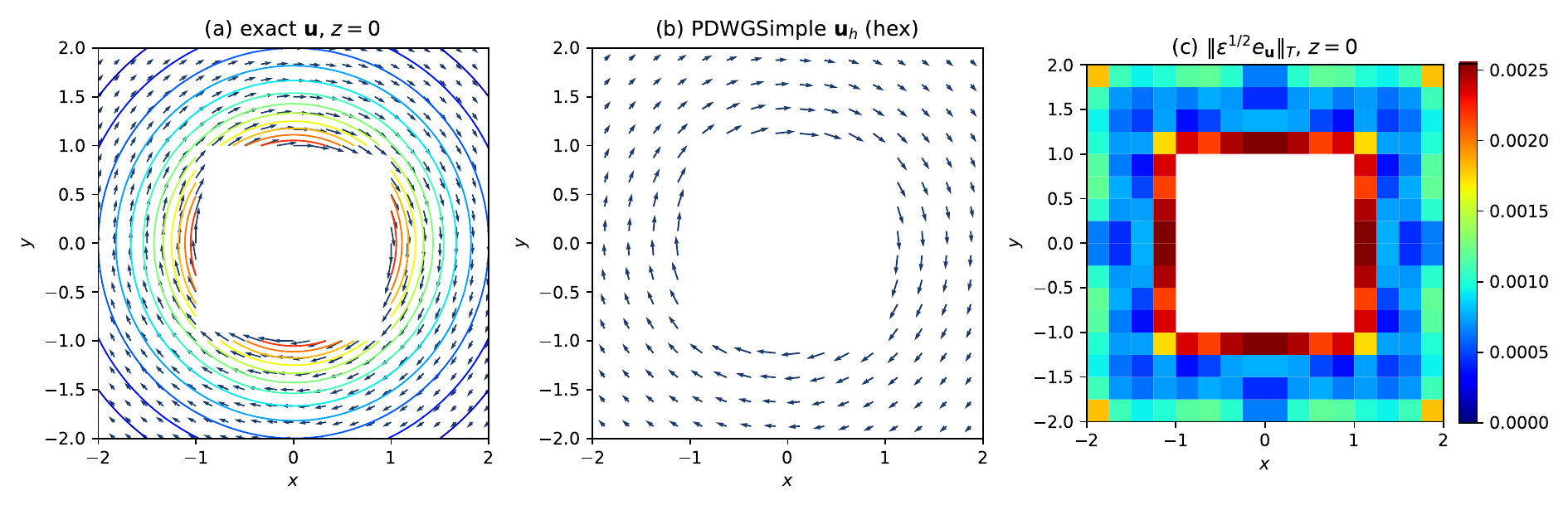}
\caption{Example 5 at $h=1/4$ (hexahedral mesh): (a) exact circulating
solution on the $z=0$ plane with $|\bu|$ contours; (b) computed
solution; (c) elementwise error distribution. The white square is the
hole cross-section.}
\label{fig:ex5}
\end{figure}

\begin{table}[htbp]\centering
\caption{Example 5. Errors and convergence rates on the three mesh
families. The tetrahedral level $h=1/16$ ($\approx 1.2\times 10^{6}$
elements, $\approx 1.5\times 10^{7}$ unknowns, $\approx 1.7\times
10^{8}$ nonzero matrix entries) was computed with a GPU-accelerated
segmented LSMR implementation. At the same $h$ a tetrahedral
mesh contains about six times as many elements as the hexahedral one.}
\label{tab:ex5}
\small
\begin{tabular}{c|cc|cc|cc}
\toprule
& \multicolumn{2}{c|}{Hexahedral} & \multicolumn{2}{c|}{Tetrahedral}
& \multicolumn{2}{c}{Polyhedral}\\
$1/h$ & $\|e_{\bu}\|_h$ & Rate & $\|e_{\bu}\|_h$ & Rate
& $\|e_{\bu}\|_h$ & Rate\\
\midrule
2 & 1.7918e-01 &  & 9.5079e-02 &  & 1.8738e-01 & \\
4 & 7.3610e-02 & 1.28 & 4.0424e-02 & 1.23 & 3.3606e-01 & $-0.84$\\
8 & 2.3702e-02 & 1.63 & 1.8871e-02 & 1.10 & 1.7842e-01 & 0.91\\
16 & 6.7647e-03 & 1.81 & 9.2716e-03 & 1.03 & 6.9131e-02 & 1.37\\
\bottomrule
\end{tabular}
\end{table}

The exact solution is smooth in $\Omega$ (the singularity of
$\nabla\theta$ lies inside the hole), and first-order convergence is
observed on the hexahedral and tetrahedral families, the hexahedral
rate climbing to $1.63$ and $1.81$ on the two finest levels and the
tetrahedral rates $1.23$, $1.10$, $1.03$ settling to first order.
On the polyhedral
family the $h=1/2$ level has only $48$ elements and is clearly
pre-asymptotic (the error increases from $h=1/2$ to $h=1/4$); from
$h=1/4$ onwards the rate recovers to $0.91$ and then $1.37$ at
$h=1/16$, in line with the other two families.

\subsection{Example 6: two through-holes with a smooth solution}
\label{sec:ex6}

We now turn to the multi-hole configurations of \cite{LW2026}. Let
$\Omega=(-2,2)\times(-2,6)\times(0,1)\setminus(\overline{H_C\cup H_D})$
with two disjoint square through-holes
\[
H_C=[-1.5,1.5]\times[-1.5,1.5]\times[0,1],\qquad
H_D=[-1.5,1.5]\times[2.5,5.5]\times[0,1],
\]
i.e. the domain $\Omega_C$ of \cite[Section~8.2]{LW2026}: the
cross-section perpendicular to the $z$-axis has genus two, so the
first Betti number of $\Omega$ is two, while $\Gamma=\partial\Omega$
remains connected ($J=0$) and no flux constraint is needed. We take
$\eps=I$ and the smooth exact solution
\begin{equation}\label{eq:ex6u}
\bu=\big(\sin x\sin y\sin z,\; xyz,\; (x+1)(y+1)(z+1)\big),
\end{equation}
with $f=\dvv\bu$, $\bg=\curl\bu$ and $\chi=\bu\times\bn$ derived
accordingly.

\begin{figure}[htbp]\centering
\includegraphics[width=\textwidth]{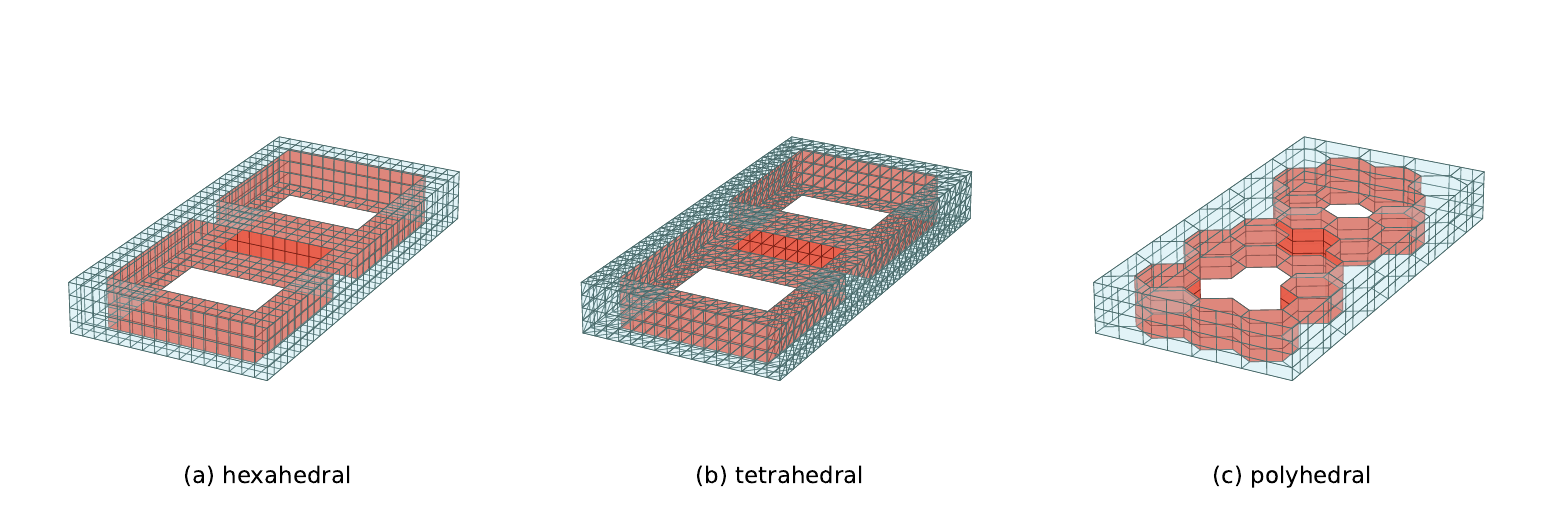}
\caption{Example 6. The three mesh families on the two-hole domain
($h=1/4$); the hole walls are highlighted in red.}
\label{fig:meshtwoholes}
\end{figure}

\begin{figure}[htbp]\centering
\includegraphics[width=\textwidth]{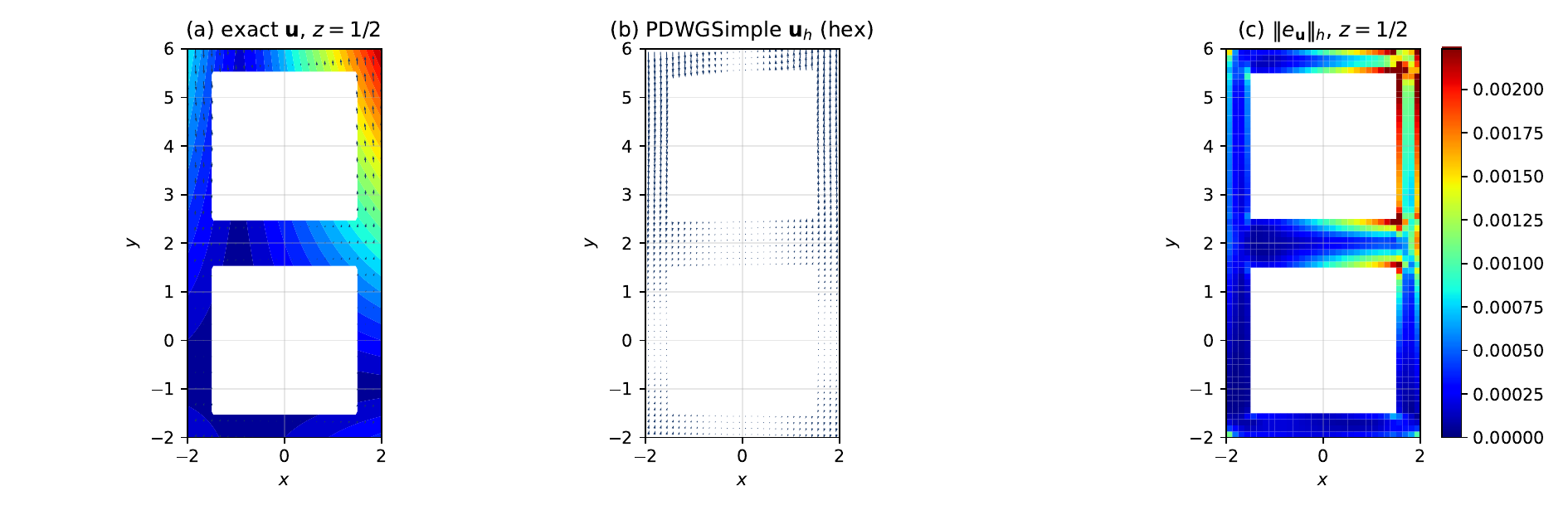}
\caption{Example 6 at $h=1/8$ (hexahedral mesh): (a) exact solution on
the $z=0.5$ plane with $|\bu|$ contours; (b) computed solution; (c)
elementwise error distribution. The white squares are the hole
cross-sections.}
\label{fig:ex6}
\end{figure}

\begin{table}[htbp]\centering
\caption{Example 6. Errors and convergence rates on the three mesh
families.}
\label{tab:ex6}
\small
\begin{tabular}{c|cc|cc|cc}
\toprule
& \multicolumn{2}{c|}{Hexahedral} & \multicolumn{2}{c|}{Tetrahedral}
& \multicolumn{2}{c}{Polyhedral}\\
$1/h$ & $\|e_{\bu}\|_h$ & Rate & $\|e_{\bu}\|_h$ & Rate
& $\|e_{\bu}\|_h$ & Rate\\
\midrule
2 & 1.1974e+00 &  & 1.0136e+00 &  & 1.3869e+00 & \\
4 & 6.9384e-01 & 0.79 & 3.7521e-01 & 1.43 & 1.2416e+00 & 0.16\\
8 & 2.6065e-01 & 1.41 & 1.5517e-01 & 1.27 & 4.6287e-01 & 1.42\\
16 & 8.1037e-02 & 1.69 & 7.1866e-02 & 1.11 & 2.0194e-01 & 1.20\\
\bottomrule
\end{tabular}
\end{table}

The solution is smooth on $\overline\Omega$, and the simplified scheme
recovers the optimal first-order convergence on the hexahedral family,
with rates $1.41$ and $1.69$ at the two finest levels
(Table~\ref{tab:ex6}); the tetrahedral family shows rates $1.27$ and
$1.11$ at the two finest levels, and the
polyhedral family---whose coarsest level has only $12$ elements on this
$4\times8\times1$ domain---recovers from its pre-asymptotic start to
rates $1.42$ and $1.20$ at the two finest levels.
The presence of two through-holes does not affect the convergence
behavior, in agreement with the full scheme tested in \cite{LW2026}.

\subsection{Example 7: two holes of different shape with a corner
singularity}
\label{sec:ex7}

In the last example the two holes have \emph{different} shapes. With
the same exterior box as in Example~6, let
$\Omega=(-2,2)\times(-2,6)\times(0,1)\setminus(\overline{H_C\cup H_L})$,
where $H_C$ is the square hole of Example~6 and
\[
H_L=\big([-1.5,1.5]\times[2.5,4.0]\;\cup\;[-1.5,-0.5]\times[4.0,5.5]
\big)\times[0,1]
\]
is an L-shaped through-hole. Around the corner $(1.5,1.5)$ of the
square hole, which is a re-entrant corner of $\Omega$ with opening
angle $3\pi/2$, we place the singular exact solution
\begin{equation}\label{eq:ex7u}
\bu=\nabla\varphi,\qquad
\varphi=r^{5/3}\sin(2\theta'),\qquad
\theta'=\theta+\tfrac{\pi}{2},
\end{equation}
where $(r,\theta)$ are polar coordinates around $(1.5,1.5)$ in the
$xy$-plane. Then $\bg=\curl\bu=\mathbf 0$ and
$f=\Delta\varphi=-\frac{11}{9}\,r^{-1/3}\sin(2\theta')\in
L^2(\Omega)$, and $\bu\in H^{5/3-\sigma}(\Omega)$ for any $\sigma>0$ but
$\bu\notin H^{5/3}(\Omega)$. The angular mode $m=2$ in
\eqref{eq:ex7u} is chosen so that both $\varphi$ and $\nabla\varphi$
are single-valued and smooth across the branch cut of the polar angle
(the ray $\theta'=3\pi/2$ emanating from the corner), which lies
partly inside $\Omega$; the classical mode $m=2/3$ would introduce a
spurious discontinuity there. The singularity is an edge singularity
along the vertical edge $\{x=1.5,\,y=1.5\}$ of the square hole, and
the L-shaped hole additionally tests the scheme on a nonconvex hole
cross-section.

\begin{figure}[htbp]\centering
\includegraphics[width=\textwidth]{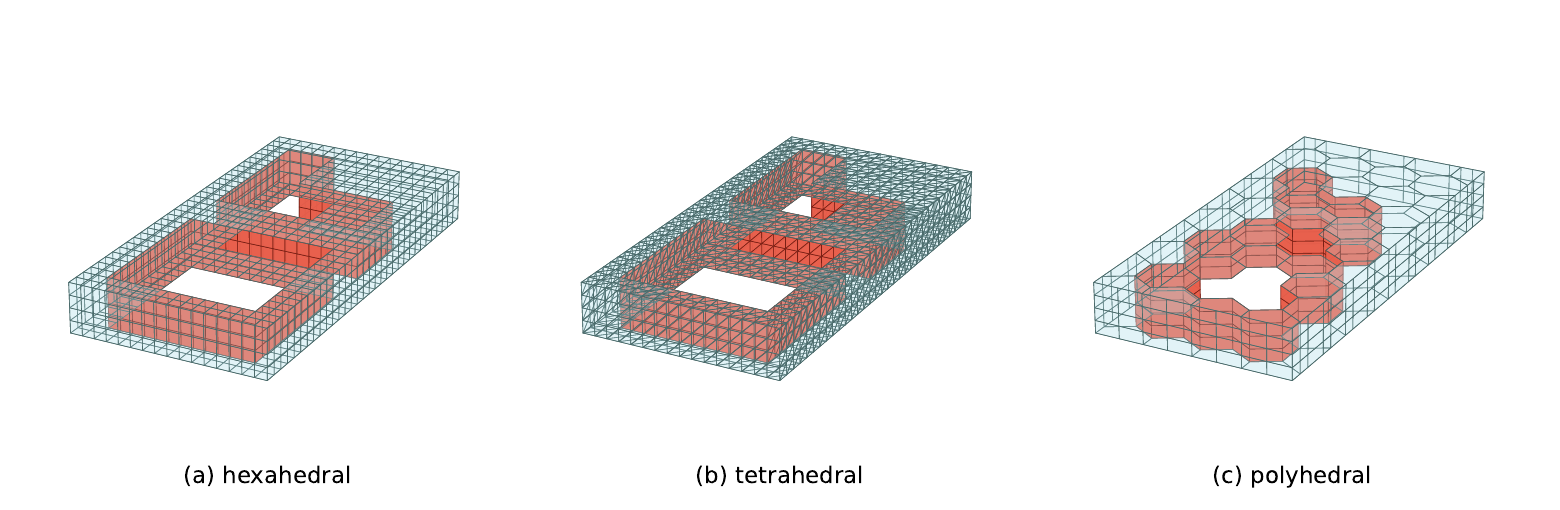}
\caption{Example 7. The three mesh families on the domain with a
square and an L-shaped through-hole ($h=1/4$); the hole walls are
highlighted in red.}
\label{fig:meshtwoholesL}
\end{figure}

\begin{figure}[htbp]\centering
\includegraphics[width=\textwidth]{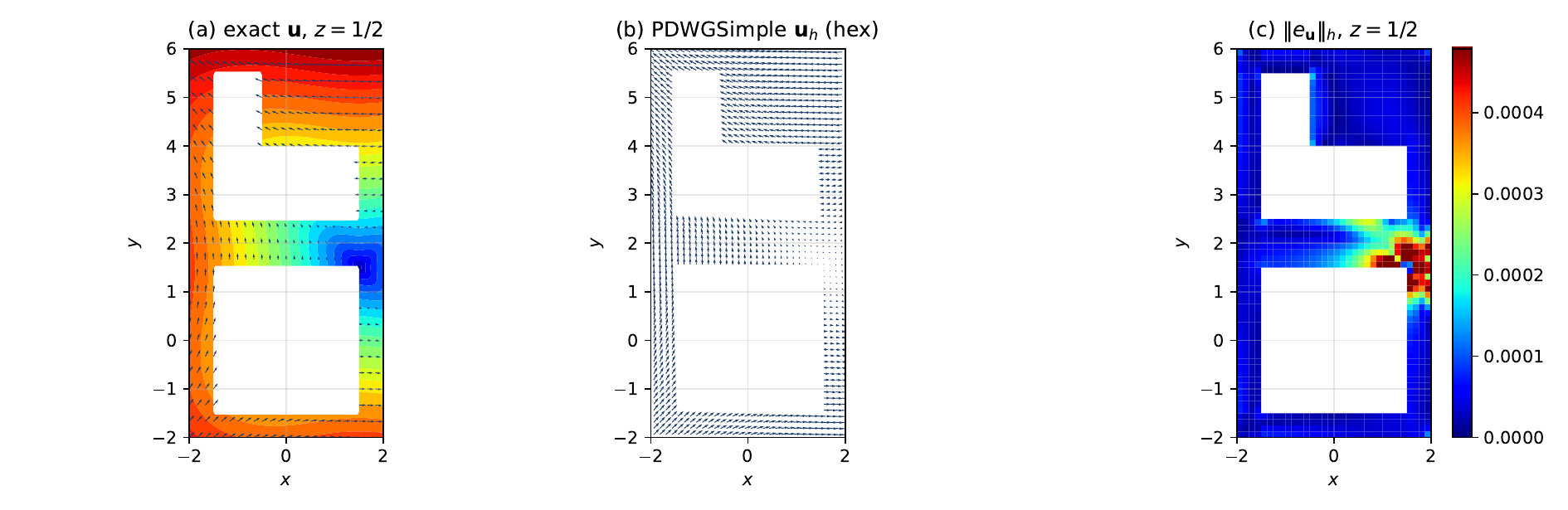}
\caption{Example 7 at $h=1/8$ (hexahedral mesh): (a) exact solution on
the $z=0.5$ plane with $|\bu|$ contours (the singularity sits at the
inner corner $(1.5,1.5)$ of the square hole); (b) computed solution;
(c) elementwise error distribution.}
\label{fig:ex7}
\end{figure}

\begin{table}[htbp]\centering
\caption{Example 7. Errors and convergence rates on the three mesh
families.}
\label{tab:ex7}
\small
\begin{tabular}{c|cc|cc|cc}
\toprule
& \multicolumn{2}{c|}{Hexahedral} & \multicolumn{2}{c|}{Tetrahedral}
& \multicolumn{2}{c}{Polyhedral}\\
$1/h$ & $\|e_{\bu}\|_h$ & Rate & $\|e_{\bu}\|_h$ & Rate
& $\|e_{\bu}\|_h$ & Rate\\
\midrule
2 & 9.5006e-02 &  & 1.0692e-01 &  & 5.8700e-01 & \\
4 & 4.7181e-02 & 1.01 & 4.9069e-02 & 1.12 & 2.8209e-01 & 1.06\\
8 & 1.8472e-02 & 1.35 & 2.3475e-02 & 1.06 & 1.5843e-01 & 0.83\\
16 & 6.5503e-03 & 1.50 & 1.1477e-02 & 1.03 & 7.1883e-02 & 1.14\\
\bottomrule
\end{tabular}
\end{table}

Despite the reduced regularity $H^{5/3-\sigma}$ and the mixed hole
geometry, the simplified scheme converges on all three mesh families
(Table~\ref{tab:ex7}), with rates $1.01$--$1.50$ on the hexahedral
family, $1.06$ and $1.03$ on the tetrahedral family, and
$0.83$--$1.14$ on the
polyhedral family---all above the theoretical bound $O(h^{2/3})$ of
Remark~\ref{rem:rates}; as in Example~6, the coarsest polyhedral level
($14$ elements) is pre-asymptotic. The error is concentrated along the
singular edge, as shown in Figure~\ref{fig:ex7}(c).

\subsection{Summary of convergence}\label{sec:conv}

\begin{figure}[htbp]\centering
\includegraphics[width=\textwidth]{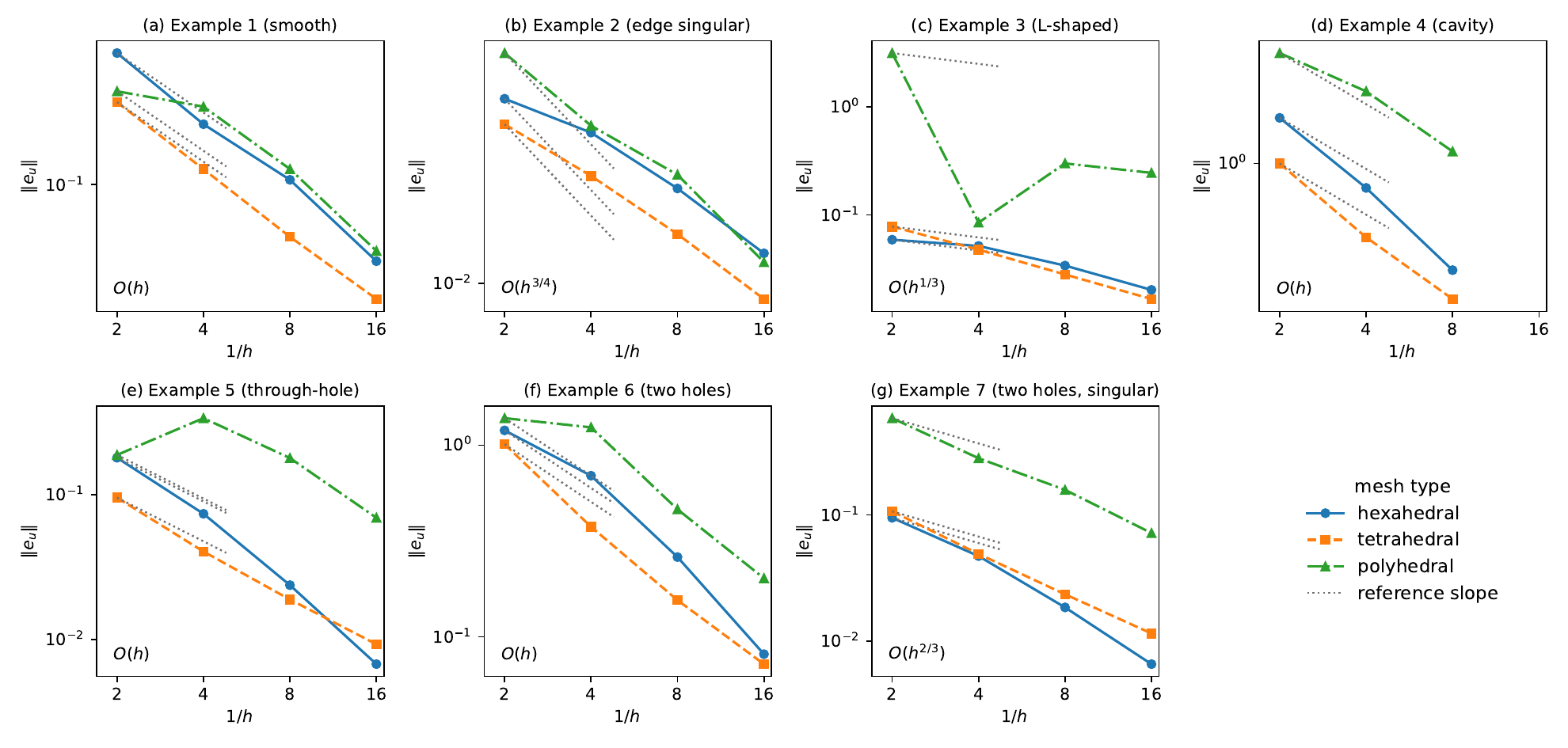}
\caption{Convergence of the simplified PDWG scheme for Examples 1--7
on hexahedral (blue), tetrahedral (orange) and polyhedral (green)
meshes. Dashed gray lines indicate the reference slopes $O(h^r)$ with
$r=1,\,3/4,\,1/3,\,1,\,1,\,1,\,2/3$, respectively, matching the
theoretical bounds of Remark~\ref{rem:rates}.}
\label{fig:conv}
\end{figure}

Figure~\ref{fig:conv} collects the convergence curves of all seven
examples on the three mesh families in logarithmic scale, together
with reference slopes. For the smooth problems (Examples 1, 4, 5 and
6) the simplified scheme attains the optimal order $O(h)$; for the
low-regularity problems (Examples 2, 3 and 7) the observed rate
reflects the reduced regularity consistently across the three mesh
families: on the hexahedral and tetrahedral families the observed
rates agree with the regularity-limited theoretical bounds of
Remark~\ref{rem:rates}, while on the polyhedral family the geometric
aliasing of the irregular domains and the coarse pre-asymptotic
levels dominate the coarse meshes before the predicted trend
emerges. Two effects should be kept in mind when reading the
polyhedral columns. First, the staircased approximation of the
oblique or curved boundaries introduces an $O(h)$ geometric error
whose element volumes oscillate by a few per cent from level to
level (for Example~3 the mesh volumes are $3.0004$, $2.9268$,
$3.0798$ and $2.9844$ against the exact value $3.0$), which explains
the occasional non-monotone rates (e.g.\ $-1.83$ on the L-shaped
domain) without contradicting the asymptotic trend. Second, the
coarsest polyhedral levels contain only $12$--$48$ elements and are
pre-asymptotic; the rebound of the error between them (e.g.\ $-0.84$
in Example~5) is a small-mesh effect, not a stability defect. The
same remark applies to the mild rate oscillations on the smooth
problems (e.g.\ $1.20\to0.93\to1.37$ in Example~1), which reflect
the center-sampled nature of the error norm rather than any
instability. Overall the experiments confirm
that eliminating the slack variable does not degrade the approximation
of the primal variable---in agreement with the a priori estimate of
Theorem~\ref{thm:uerr}---while reducing the system size by about one
fifth.

\section{Concluding remarks}\label{sec:conclusion}

We have introduced and validated a simplified version of the
primal-dual weak Galerkin finite element method of \cite{LW2026} for
div--curl systems with tangential boundary conditions. The slack
variable $\bs$ of the original formulation is removed entirely: the
simplified scheme keeps only the dual variables $(\lambda,\bq)$ and
the primal variable $\bu$, has a $5\times5$ block element matrix, and
for the lowest-order scheme considered here saves $19\%$--$21\%$ of
the degrees of freedom on tetrahedral, hexahedral and polyhedral
meshes. The coefficient matrix is singular,
but its null space is confined to the $(\lambda,\bq)$ block and admits
the exact algebraic description \eqref{eq:kerdesc}, and the exactly
assembled right-hand side is orthogonal to the kernel, so a discrete
solution exists and the primal variable is uniquely recovered by any
least-squares or minimum-norm solver; the flux constraints on the
internal boundary components are enforced by one scalar multiplier per
component. The
numerical experiments cover smooth, edge-singular, corner-singular and
topologically nontrivial configurations---including domains with two
through-holes of identical or different shape---on three mesh
families. The observed rates are consistent with the optimal or
regularity-limited theoretical bounds, with the caveat that on
polyhedral partitions of the irregular domains the geometric
aliasing of the approximated boundary dominates the coarse levels. The
combination of simplicity, robustness and mesh flexibility makes the
simplified scheme an attractive alternative to the original
formulation, in particular on general polyhedral partitions of
irregular domains. The a priori error estimate of
Section~\ref{sec:error} is of the same order as that of the original
scheme, and its proof is strictly shorter, since all terms involving
the slack variable vanish identically. Future work includes an explicit characterization of the
$\bq$-modes in \eqref{eq:kerdesc} through the associated discrete
de~Rham complex, a quotient-space inf--sup theory for the singular
formulation, higher-order variants of the simplified scheme, and
efficient kernel-aware preconditioners for the singular saddle-point
systems.



\begin{thebibliography}{99}\small

\bibitem{LW2026}
Y.~Liu and J.~Wang,
A primal-dual weak Galerkin method for div--curl systems under
minimal regularity assumptions,
{\em Computers \& Mathematics with Applications}, 213 (2026),
pp.~225--241. \url{https://doi.org/10.1016/j.camwa.2026.04.022}

\bibitem{CDTW2022}
S.~Cao, C.~Wang and J.~Wang,
A new numerical method for div--curl systems with low regularity
assumptions,
{\em Computers \& Mathematics with Applications}, 114 (2022),
pp.~47--59. \url{https://doi.org/10.1016/j.camwa.2022.03.015}

\bibitem{WangWang2016}
C.~Wang and J.~Wang,
A primal-dual weak Galerkin finite element method for second order
elliptic equations in non-divergence form,
{\em Mathematics of Computation}, 87 (2018), pp.~515--545.

\bibitem{Amrouche1998}
C.~Amrouche, C.~Bernardi, M.~Dauge and V.~Girault,
Vector potentials in three-dimensional non-smooth domains,
{\em Mathematical Methods in the Applied Sciences}, 21 (1998),
pp.~823--864.

\bibitem{Fernandes1997}
P.~Fernandes and G.~Gilardi,
Magnetostatic and electrostatic problems in inhomogeneous anisotropic
media with irregular boundary and mixed boundary conditions,
{\em Mathematical Models and Methods in Applied Sciences}, 7 (1997),
pp.~957--991.

\bibitem{FongSaunders2011}
D.~C.-L. Fong and M.~Saunders,
LSMR: An iterative algorithm for sparse least-squares problems,
{\em SIAM Journal on Scientific Computing}, 33 (2011),
pp.~2950--2971.

\bibitem{WangYe2013}
J.~Wang and X.~Ye,
A weak Galerkin finite element method for second-order elliptic
problems,
{\em Journal of Computational and Applied Mathematics}, 241 (2013),
pp.~103--115.

\bibitem{WangWangWG2016}
C.~Wang and J.~Wang,
An efficient numerical scheme for the biharmonic equation by weak
Galerkin finite element methods on polygonal or polyhedral meshes,
{\em Computers \& Mathematics with Applications}, 68 (2014),
pp.~2314--2330.

\bibitem{MuWangYe2015}
L.~Mu, J.~Wang and X.~Ye,
A weak Galerkin finite element method with polynomial reduction,
{\em Journal of Computational and Applied Mathematics}, 285 (2015),
pp.~45--58.

\bibitem{ChenWang2017}
L.~Chen, J.~Wang, Y.~Wang and X.~Ye,
An auxiliary space multigrid preconditioner for the weak Galerkin
method,
{\em Computers \& Mathematics with Applications}, 70 (2015),
pp.~330--344.

\bibitem{Monk2003}
P.~Monk,
{\em Finite Element Methods for Maxwell's Equations},
Oxford University Press, New York, 2003.

\bibitem{Nedelec1980}
J.-C. N\'ed\'elec,
Mixed finite elements in $\R^3$,
{\em Numerische Mathematik}, 35 (1980), pp.~315--341.

\bibitem{RaviartThomas1977}
P.-A. Raviart and J.-M. Thomas,
A mixed finite element method for 2nd order elliptic problems,
in {\em Mathematical Aspects of Finite Element Methods},
Lecture Notes in Mathematics 606, Springer, Berlin, 1977,
pp.~292--315.

\bibitem{GiraultRaviart1986}
V.~Girault and P.-A. Raviart,
{\em Finite Element Methods for Navier--Stokes Equations},
Springer-Verlag, Berlin, 1986.

\bibitem{BoffiBrezziFortin2013}
D.~Boffi, F.~Brezzi and M.~Fortin,
{\em Mixed Finite Element Methods and Applications},
Springer, Heidelberg, 2013.

\bibitem{BenziGolubLiesen2005}
M.~Benzi, G.~H. Golub and J.~Liesen,
Numerical solution of saddle point problems,
{\em Acta Numerica}, 14 (2005), pp.~1--137.

\bibitem{BochevLehoucq2005}
P.~Bochev and R.~B. Lehoucq,
On the finite element solution of the pure Neumann problem,
{\em SIAM Review}, 47 (2005), pp.~50--66.

\end{thebibliography}
\end{document}